\documentclass[smallcondensed,envcountsect]{svjour3}
\usepackage{amsmath,amssymb,amsfonts,mathrsfs,array}
\usepackage{enumitem}
\usepackage{multirow}
\usepackage{graphicx,subfigure,color,soul}
\usepackage{lscape}
\usepackage{hyperref}
\usepackage{diagbox}
\usepackage{tikz-cd}
\usepackage{marginnote}
 
\graphicspath{{figures/}}

\def\cdotd{\cdot,\cdot} 

\def\CC{\mathbb{C}}
\def\RR{\mathbb{R}}

\def\TT{\widetilde T}

\def\rR{\mathcal{R}}
\def\eE{\mathcal{E}}

\def\gG{\mathcal{G}}
\def\fF{\mathcal{F}}

\def\tT{\mathcal{T}}
\def\dD{\mathcal{D}}

\def\hH{\mathcal{H}}

\def\bn{\boldsymbol{n}}

\def\rr{\mathfrak{r}}

\def\at{\hbox{ at }}
\def\On{\hbox{ on }}

\def\In{\hbox{ in }}
\def\Forall{\hbox{ for all }}
\def\For{\hbox{ for }}
\def\osc{\emph{osc}}
\smartqed

\def\f{\frac}

\def\beq#1\eeq{\begin{equation}#1\end{equation}}
\def\bal#1\eal{\begin{align}#1\end{align}}
\def\baled#1\ealed{\begin{aligned}#1\end{aligned}}
\def\baln#1\ealn{\begin{align*}#1\end{align*}}

\def\la{\langle}
\def\ra{\rangle}
\def\cdotd{\cdot,\cdot}

\newtheorem{thm}{Theorem}[section]
\newtheorem{lem}[thm]{Lemma}

\newtheorem{rmk}[thm]{Remark}
\numberwithin{equation}{section}

\begin{document}

\title{Optimal rational approximation with anisotropic adaptive finite elements for the spectral fractional Helmholtz equation
    \thanks{
    The first author was supported by the Research Grant of Kwangwoon University in 2025 and by the National Research Foundation of Korea (NRF) grant funded by the Korea government (MSIT) (RS-2026-25604115).
The third author was supported by the National Research Foundation of Korea(NRF) grant  funded by the Korea government(MSIT) (IRIS RS-2023-00240864).}}
 \titlerunning{Fractional Helmholtz equation}

 \author{Youngho Min \and Young Ju Lee \and Seungil Kim}
 \institute{
 Y. Min \at Ingenium College, Kwangwoon University, Seoul 01897, South Korea\\
        \email{ymin@kw.ac.kr}
\and
Y.  Lee \at Mathematics Department, Texas State University, San Marcos 78666, TX, US 
        \email{yjlee@txstate.edu}
\and
 S. Kim \at Department of Mathematics, Kyung Hee University, Seoul 02447, South Korea\\
        \email{sikim@khu.re.kr}        
 }


\maketitle
\begin{abstract}
In this paper, we study a numerical method for the fractional Helmholtz equation defined through the spectral 
fractional Laplacian. The numerical method  consists of two-stage approximation framework. 
In the first stage, we show that  the fractional function associated with the fractional Helmholtz equation 
has a perturbed Markov structure, which is exploited  to construct exponentially convergent optimal rational 
approximations. The resulting approximation decomposes the problem into one Helmholtz equation  and a collection of 
singularly perturbed reaction-diffusion equations. In the second stage for the finite element discretization, 
we develop a robust residual-based anisotropic \emph{a posteriori} error estimator that accounts for the different 
parameter-dependent and directional scales of these components. Under appropriate mesh assumptions, 
we establish a reliability estimate in a weighted product energy norm with a constant independent of 
the reaction-diffusion parameters and the rational approximation order, 
together with an $L^2$-norm estimate for the summed approximation. 
The rational and finite element error estimates are then combined to obtain  an overall error bound. 
Numerical experiments demonstrate the effectiveness of the proposed estimator and adaptive strategy.
\end{abstract}

\section{Introduction}
In this paper, we consider the fractional Helmholtz equation
with a positive wavenumber $k$ and $0<\alpha<1$,
\beq\label{main}
\baled
((-\Delta)^\alpha-k^2)u&=f \In \Omega,\\
u&=0 \On \Gamma,
\ealed
\eeq
where $\Omega$ is a bounded domain in $\RR^2$ with a piecewise smooth boundary
$\partial\Omega=\Gamma$ and $f\in L^2(\Omega)$.
Fractional models arise naturally in media exhibiting nonlocality, anomalous diffusion,
or long-range interactions, with applications including reaction-diffusion systems \cite{RD_anomalous,Volpert2013},
transport phenomena \cite{plasma_anomalous,Metzler200267}, and geophysical models \cite{Chave20121,Weiss}.
For general reviews of fractional diffusion and fractional Laplace operators, we refer to
\cite{NumFrac,comp_frac,FracLap-WhatIsIt,MK04}.

Several definitions of the fractional Laplacian are used in the literature, including
the Riesz \cite{AB15,Ainsworth-Glusa,BLP_int}, regional
\cite{ainsworth_glusa2,Regional_Laplacian}, and spectral \cite{BP17} fractional Laplacians. 
In this work, we adopt the spectral definition
$$(-\Delta)^\alpha u=\sum_{n=1}^\infty\lambda_n^\alpha u_n\varphi_n \quad \text{for } u=\sum_{n=1}^\infty u_n\varphi_n,$$
where $\{(\lambda_n,\varphi_n)\}_{n=1}^\infty$ are the Dirichlet eigenpairs of
$-\Delta$, with $\{\varphi_n\}_{n=1}^\infty$ forming an orthonormal basis of $L^2(\Omega)$.
The spectral fractional Laplacian can be interpreted as a Dirichlet-to-Neuman operator 
of a singular differential equation in an extended domain \cite{ainsworth_glusa3,Caffarelli_Stinga,NOS15}.

Assuming that $k^2$ is not in the spectrum of $(-\Delta)^\alpha$, the solution of
\eqref{main} can be written as
\beq\label{solop}
u=((-\Delta)^\alpha-k^2)^{-1}f:=\gG(-\Delta)f,
\qquad
\gG(\lambda)=(\lambda^\alpha-k^2)^{-1},
\eeq
or, equivalently,
\beq\label{solform}
u=\sum_{n=1}^\infty
\f{f_n}{\lambda_n^\alpha-k^2}\varphi_n
=\sum_{n=1}^\infty\gG(\lambda_n)f_n\varphi_n
\eeq
for $f=\sum_{n=1}^\infty f_n \varphi_n$.
The fractional operator may introduce limited regularity and boundary singularities;
for example, under suitable assumptions the boundary behavior involves fractional powers of the
distance to $\partial\Omega$ (and a logarithmic correction when $\alpha=1/2$)
\cite{Caffarelli_Stinga}. Such reduced regularity presents a challenge for standard
finite element approximations.

A numerical method for \eqref{main} based on an extension formulation was developed in
\cite{antil_FH,Weiss}. It interprets the fractional Helmholtz operator through a
degenerate differential problem in one higher dimension and employs a hybrid
spectral-finite element discretization. While quasi-optimal convergence is obtained,
the approach requires information about eigenfunctions.

In this work, we propose an alternative approach based on exponentially convergent rational approximations of
$$\gG(\lambda)=(\lambda^\alpha-k^2)^{-1}.$$
We first show that $\gG$ can be represented as a Markov function perturbed by a rational function $s_1\in\rR_1$ 
having a simple pole. Here $\rR_n$ for $n \ge1$ denotes the set of rational functions whose numerators and 
denominators are polynomials of degree at most $n-1$ and $n$, respectively.
Markov functions admit a representation
$$\fF(\lambda)=\int\f{d\nu(\xi)}{\lambda-\xi},$$
where $\nu$ is a nonnegative measure supported on an interval $(c,d)$ with
$d<0$. A classical result of \cite{Gonchar_1978,Gonchar_Giermo_78} implies exponential convergence
of optimal rational approximations $r_n\in\rR_n$ to such functions on an interval
$[a,b]$ disjoint from the support of $\nu$. We therefore approximate
$\gG$ by
$$\mathfrak r_n=s_1+r_n.$$

A key feature of this approximation is its partial fraction representation
$$\mathfrak r_n(x)=\f{\nu_0}{x-\sigma_0}+\sum_{j=1}^n\f{\nu_j}{x+\sigma_j},
\qquad \nu_j>0,$$
which yields the sum-of-resolvents approximation
\beq\label{app}
u\approx u^r
=
\nu_0(-\Delta-\sigma_0)^{-1}f
+\sum_{j=1}^n\nu_j(-\Delta+\sigma_j)^{-1}f.
\eeq
Thus the nonlocal fractional problem is reduced to a collection of uncoupled
second-order elliptic problems that can be solved in parallel. The first component
has Helmholtz character and accounts for oscillations, whereas components with large
$\sigma_j$ behave as singularly perturbed reaction-diffusion problems and may exhibit
thin boundary layers \cite{Melenk,Schatz_singular}. Consequently, the rational
approximation naturally separates the two principal numerical difficulties of the
fractional Helmholtz problem: interior oscillations and boundary layers.

This combination makes the choice of spatial mesh nontrivial. Boundary-fitted graded
meshes, such as Shishkin-type meshes, are effective for singularly perturbed
reaction-diffusion problems \cite{Const_Xeno,spp_styne,shishkin_grid} and have also
been used for fractional diffusion problems \cite{kh_fractional}. However, concentrating mesh
points near the boundary may leave insufficient resolution for interior oscillations.
Conversely, uniform refinement capable of resolving the Helmholtz component can be
unnecessarily expensive for thin boundary layers.

We therefore develop an adaptive finite element method with anisotropic mesh refinement.
A residual-based \emph{a posteriori} error estimator identifies regions requiring
refinement, while anisotropic refinement efficiently resolves thin boundary layers
without unnecessarily refining in tangential directions. At the same time, the
estimator drives refinement where the Helmholtz component is insufficiently resolved.
Our analysis builds on residual estimates for reaction-diffusion problems
\cite{kunert05,verfurth} and the Helmholtz analysis of \cite{sauter_dofler}.
We establish reliability and local efficiency of the estimator under appropriate
mesh assumptions, obtaining a unified adaptive framework for the heterogeneous
collection of resolvent problems in \eqref{app}.

The main contributions of this work are therefore twofold. First, we construct and
analyze an exponentially convergent optimal rational approximation of the fractional
Helmholtz solution operator, reducing its evaluation to independent Helmholtz and
reaction-diffusion problems. Second, we develop an anisotropic adaptive finite
element framework with robust residual-based \emph{a posteriori} error estimation
for their numerical solution.

The paper is organized as follows. In Section~2, we derive an integral representation
of $\gG$ as a Markov function perturbed by a single pole. In Section~3, we analyze
the optimal rational approximation $u^r=\rr_n(-\Delta)f$ of $u$.
Section~4 develops the anisotropic adaptive finite element approximation
$u_h^r$ of $u^r$ and the associated residual-based \emph{a posteriori} error estimator. 
Finally, Section~5 presents numerical experiments illustrating the theoretical results.

\section{Integral representation of $\gG$.}
It is well-known that the fractional function $x^{-\alpha}$ can be expressed using the Balakrishnan formula
$$x^{-\alpha}=\f{\sin(\alpha\pi)}{\pi}\int_{-\infty}^0   \f{|\xi|^{-\alpha}}{x-\xi} d\xi,$$
see e.g., \cite{lunardi}.
The fractional function is a classical example of Markov functions and plays n significant role in  studying 
anomalous diffusion problems. 
In particular when $\alpha=1/2$, it is fundamentally involved  in the development of  approximate 
radiation conditions  for wave propagation problems \cite{DK-SRev,kh_waveguide,kh_corner,pertwg,maxwellcrbc}.
Since the fractional function belongs to the class of Markov functions, various  effective numerical methods based on 
rational approximation  have been developed.

Now, we derive an integral representation for the function $\gG$ associated with 
the fractional Helmholtz operator. 
This representation will serve as the foundation 
of the theoretical verification for the existence of an optimal rational 
approximation to $\gG$.

\begin{thm}
Let $a$ be a positive real number and $0<\alpha<1$.
Then, it holds that for $x>0$ with $x^{\alpha}\neq a$, 
\beq\label{intform}
\f{1}{x^\alpha-a}=\f{\sin(\alpha\pi)}{\pi}\int_{-\infty}^0 
\f{|\xi|^{\alpha}}{|\xi|^{2\alpha}-2a|\xi|^{\alpha}\cos(\alpha\pi) + a^{2}}\f{1}{x-\xi}d\xi 
+ \f{a^{(1-\alpha)/\alpha}}{\alpha(x-a^{1/\alpha})}.
\eeq
\end{thm}
\begin{proof}
Let us introduce two real parameters $R$ and $\eta$ such that 
$R>0$ and $\pi/2<\eta<\pi$.
Let $C$ be a keyhole contour in the complex plane $\CC$ of $z=re^{i\theta}$
composed of $C_1$, $C_2$, $C_3$, and $C_4$, 
where $C_1$ and $C_3$ are the arcs of the circles centered at the origin of radii $R$
and $R^{-1}$, respectively, with the argument $-\eta<\theta<\eta$, and
$C_2$ and $C_4$ are rays of arguments $\theta=\eta$ and $-\eta$, respectively,
of $R^{-1}<r<R$.
We take sufficiently large $R$  so that the inside
of the contour contains $x$ and $a^{1/\alpha}$.
Then by the Cauchy integral formula we have
\baln
\f{1}{x^\alpha-a} = \f{\nu_0}{x-\sigma_0}
+\f{1}{2\pi i}\int_C \f{(\xi^\alpha-a)^{-1}}{\xi -x}d\xi:=s_1(x)+\gG_1(x),
\ealn
where $\nu_0=a^{(1-\alpha)/\alpha}/\alpha$ and $\sigma_0=a^{1/\alpha}$.
Noting that the integrals over $C_1$ and $C_3$ tend towards zero as $R\rightarrow\infty$,
one can show that
$$\gG_1(x)=\f{\sin(\alpha\pi)}{\pi}
\int_{-\infty}^0\f{|\xi|^\alpha}{|\xi|^{2\alpha}-2a|\xi|^\alpha\cos(\alpha\pi)+a^2}
\f{1}{x-\xi}d\xi$$
by taking the limit as $\eta\rightarrow \pi^-$ and $R\rightarrow \infty$, which completes the proof.
 \end{proof}

Therefore with $a=k^2$ the solution $u$ can be written as
\beq\label{exsol}\baled
u&=\f{k^{2(1-\alpha)/\alpha}}{\alpha} (-\Delta-k^{2/\alpha})^{-1}f\\
&+\f{\sin(\alpha\pi)}{\pi}\int_{-\infty}^0\f{|\xi|^\alpha}
{|\xi|^{2\alpha}-2k^2|\xi|^\alpha\cos(\alpha\pi)+k^4}(-\Delta-\xi)^{-1}fd\xi.
\ealed
\eeq
In order to find  accurate approximations to the solution $u$ presented as \eqref{exsol},
we notice that the function $\gG_1$ with $a=k^2$ is a Markov function
with the measure
$$
d\nu(\xi)=\f{\sin(\alpha\pi)}{\pi}\f{|\xi|^\alpha}
{|\xi|^{2\alpha}-2k^2|\xi|^\alpha\cos(\alpha\pi)+k^4}d\xi
$$ 
supported in $(-\infty,0)$,
and hence Gonchar's approximation theory
\cite{Gonchar_1978,Gonchar_Giermo_78,RealRat} comes into play
to find best rational approximations on a spectral range.

\section{Optimal rational approximations to the Markov function}
The solution \eqref{solform} can be achieved by the infinite series  of eigenfunctions,
however it is not feasible to take the infinite series in practice.
It may be overcame by truncating the infinite series to a finite sum,
of which the truncation error is less than a tolerance $\tau$,
that is usually set to be smaller than discretization errors. 
But it is still inefficient due to the expensive computational cost of 
finding required number of eigenfunctions.
Now we will introduce an efficient alternative based on optimal rational approximations.

Let $\lambda_{\min}$ be the smallest Dirichlet eigenvalue of $-\Delta$
and $\lambda_{\max}:=\lambda_J$ be the eigenvalue such that
the tail of the Fourier series for $f$ beyond  this eigenvalue
is negligible within a small tolerance $0<\tau<1$, i.e.,
\beq\label{trunc}
\|\sum_{j=J+1}^\infty f_j\varphi_j \|_\Omega <\tau\|f\|_{\Omega}.
\eeq
Here we denote  the $L^2$-norm on a domain $\dD$ by $\|\cdot\|_{\dD}$. 
For a desirable approximation on the main spectral interval 
$I_1:=[\lambda_{\min},\lambda_{\max}]$,
we will seek a rational approximation to the Markov function $\gG_1$ 
on the spectral region $I_1$ satisfying 
$$r_n =\arg\min_{s_n\in\rR_n}\|\gG_1 -s_n\|_{L^\infty(I_1)}.$$

\subsection{Convergence rate of optimal rational approximants to the Markov function}

We briefly review the theory on an optimal rational approximation on $I_1$ to the Markov function $\gG_1$, 
whose measure is supported in $I_2=(-\infty,0]$ disjoint from $I_1$, that is developed in 
\cite{Gonchar_1978,Gonchar_Giermo_78}.

Denoting $R=\hat\CC\setminus(I_1\cup I_2)$ as a subset of the extended plane $\hat\CC=\CC\cup\{\infty\}$, 
the triple $(R,I_1,I_2)$, consisting of the open and connected domain $R$
and two boundary components $I_1$ and $I_2$, is called a condenser.
As the condenser $(R,I_1,I_2)$ is doubly connected, it is conformally equivalent
to an annulus region $R_\rho=\{ 1<|z|<\rho\}$.
The outer radius $\rho$ is uniquely determined 
and is characterized as in the following lemma \cite{conformal_nehari}.

\begin{lem}\label{rhorate}
For two disjoint interval $I_1=[\lambda_{\min},\lambda_{\max}]$ and $I_2=(-\infty,0]$,
the condenser $(R,I_1,I_2)$ is conformally equivalent to $(R_\rho,\{|z|=1\},\{|z|=\rho\})$
with 
$$\rho=e^{\f{\pi K'(\kappa)}{2K(\kappa)}}.$$
Here the exponent $\mu(\kappa):=\f{\pi K'(\kappa)}{2K(\kappa)}$ with 
$\kappa=\f{1-\sqrt{\Lambda}}{1+\sqrt{\Lambda}}$ is called the modulus of the condenser,
where $K(\kappa)$ is the complete elliptic integral and $K'(\kappa)=K(\sqrt{1-\kappa^2})$.
\end{lem}

The outer radius $\rho$ is related to a maximal gap of
a potential function with a minimal logarithmic energy.
Indeed, for a signed measure $\sigma=\sigma_{I_1}-\sigma_{I_2}$, 
where $\sigma_{I_1}$ and $\sigma_{I_2}$ are 
Borel probability measures supported on $I_1$ and $I_2$, respectively, 
the logarithmic energy of the measure $\sigma$ is defined by
$$I(\sigma)=\iint \log\f{1}{|x-y|}d\sigma(x)d\sigma(y).$$
Then there exists the  measure $\mathfrak{t}$ having the minimal energy 
(which is called the equilibrium measure) satisfying
$$I(\mathfrak{t})=\inf_\sigma  I(\sigma),$$
where the infimum is taken all over signed Borel probability measures $\sigma$
(see e.g., \cite{ransford,logpot}).
According to  \cite[Theorem~1]{bagby_condenser},
the equilibrium potential $\Phi$ for $\mathfrak{t}$
$$\Phi(x)=\int\log\f{1}{|x-y|}d\mathfrak{t}(y)$$
takes constant values $V_1\ge 0$ and $V_2\le 0$ on $I_1$ 
and $I_2$, respectively, 
and the values of $\Phi$ in $\hat\CC$ are confined in the interval $[V_2,V_1]$. 
The maximal gap of the potential function $\Phi$ is, in fact, 
characterized by  the modulus of the condenser,
$$V_1-V_2=\log(\rho),$$
and furthermore, if $h$ is denoted by the harmonic function in $R$ such that $h=1$ on $I_1$ 
and $h=0$ on $I_2$, then
$$\Phi(x)= \log(\rho) (h(x) - h(\infty)).$$

In addition, the equilibrium potential can be approximated by 
a sequence of potential functions of discrete signed probability measures, that is,
\beq\label{pt}
\lim_{n\rightarrow\infty} \prod_{j=1}^{n}\left|\f{x-\alpha_{n,j}}{x-\beta_{n,j}}\right|^{1/n}
=\rho^{-(h(x)-h(\infty))}
\eeq
for some points $\alpha_{n,j} \in I_1$ and $\beta_{n,j}\in I_2$.
These sequences of discrete measures can be obtained, for example, 
using rational Fekete's points  in \cite{bagby_rational,logpot} 
or solving Zolotarev's min-max problem in \cite{akhiezer,zolotarev}. 
As we will see soon, the zeros $\alpha_{n,j}$ can serve as interpolation nodes
for rational approximants $r_n$ converging exponentially to the Markov function $\gG_1$
on $I_1$. 
Noting that $2n$ nodes are needed to determine $r_n=q_{n-1}/p_n\in \rR_n$
interpolating $\gG_1$, 
we have the following convergence result.
\begin{thm}\label{gonchar}
\cite[Theorem 1]{Gonchar_1978}\cite[Corollary 2.4]{BBL_optimal}
The error of optimal rational approximants has the following asymptotic behavior,
$$\lim_{n\rightarrow \infty}\inf_{s_n\in\rR_n}\|\mathcal{G}_1-s_n\|_{L^\infty(I_1)}^{1/2n} 
= \rho^{-1}.$$
In addition, for sufficiently large $n$, the rational function $r_n\in \rR_n$ 
interpolating $\mathcal{G}_1$ at $\alpha_{2n,1},\ldots,\alpha_{2n,2n}$ 
satisfying \eqref{pt} converges to $\mathcal{G}_1$ exponentially
$$\|\mathcal{G}_1-r_n\|_{L^\infty(I_1)} \lesssim \rho^{-2n}.$$
\end{thm}
Here $A\lesssim B$ means that  $A\le CB$, where $C$ is independent of the finite element mesh size and the rational
approximation order $n$, but may depend on the domain, $k$,  and $\alpha$, unless otherwise stated.
Although the representing measure of $\gG_1$ has unbounded support, the M\"obius transformation  
$\lambda=t_0+\zeta^{-1}$, with $0<t_0<\lambda_{\min}$, reduces the problem to compact intervals.
Up to an additive constant and a change of sign, the transformed function is a Markov function with a finite positive 
measure supported on $[-1/t_0,0]$, whose density is positive almost everywhere. 
Gonchar's theorem therefore applies, and conformal invariance of the condenser modulus preserves the asymptotic 
exponential convergence rate.
For the interpolation nodes in Theorem~\ref{gonchar}, we may use the parameters $\alpha_{2n,j}$, $j=1,\ldots,2n$,
obtained from rational Fekete's points or Zolotarev's min-max problems, 
however we will study an alternative way to find  them numerically in the next subsection. 

\begin{rmk} \label{rmk1}
The optimal rational approximants $r_n=p_{n-1}/q_n$ have the following properties
\cite{Gonchar_1978}.
\begin{enumerate}
\item
The polynomial $q_n$ is orthogonal to all polynomials of degree at most $n-1$
with respect to a certain measure depending on the interpolation nodes,
and so zeros of $q_n$ are all simple.
\item
Since $q_n$ has $n$ distinct zeros, $r_n$ can be written as a partial fraction of the form
(sum-of-poles)
$$r_n(x)=\sum_{j=1}^n \f{\nu_j}{x+\sigma_j}$$
with $\sigma_j>0$.
\item
In addition, the residues $\nu_j$ are all positive.
\end{enumerate}
\end{rmk}

Now, we will estimate the error of the rational approximation on 
$I_1=[\lambda_{\min},\lambda_{\max}]$ to the Markov function $\gG_1$
in terms of  $\Lambda=\lambda_{\min}/\lambda_{\max}$.
\begin{lem}\label{conv}
Assume that $\Lambda\ll 1$.
For the Markov function $\gG_1$,
there exists a sequence of rational approximants $r_n\in \rR_n$ satisfying
\baln
E_n:=\|\mathcal{G}_1-r_n\|_{L^\infty[\lambda_{\min},\lambda_{\max}]} 
\lesssim e^{-n\pi^2/\ln(4/\sqrt{\Lambda})}.
\ealn
\end{lem}
\begin{proof}
Using an identity of $\mu(\kappa)$ with $\kappa=(1-\sqrt{\Lambda})/(1+\sqrt{\Lambda})$ 
in e.g., \cite[Chap. 5]{conformal}, it can be shown that
\baln
\mu(\kappa) =\f{\pi^2}{4}\f{1}{\mu(\kappa')} \ge \f{\pi^2}{4}\f{1}{\ln(4/\kappa')}
=\f{\pi^2}{4}\f{1}{\ln\left(2(1+\sqrt{\Lambda})/\sqrt[4]{\Lambda}\right)}
\sim \f{\pi^2}{4}\f{1}{\ln\left(2/\sqrt[4]{\Lambda}\right)}
\ealn
for $\Lambda\ll 1$.
Then the desired convergence rate,
\baln
\|\mathcal{G}_1-r_n\|_{L^\infty[\lambda_{\min},\lambda_{\max}]} 
&\lesssim \rho^{-2n}\lesssim e^{-n\pi^2/\ln(4/\sqrt{\Lambda})},
\ealn
follows from Lemma~\ref{rhorate} and Theorem~\ref{gonchar}, 
which completes the proof.
 \end{proof}

\begin{figure}[tbp]
\subfigure[$k=\kappa_0^{\alpha}$ with $\kappa_0=0.25$]{\includegraphics[width=0.48\textwidth]
{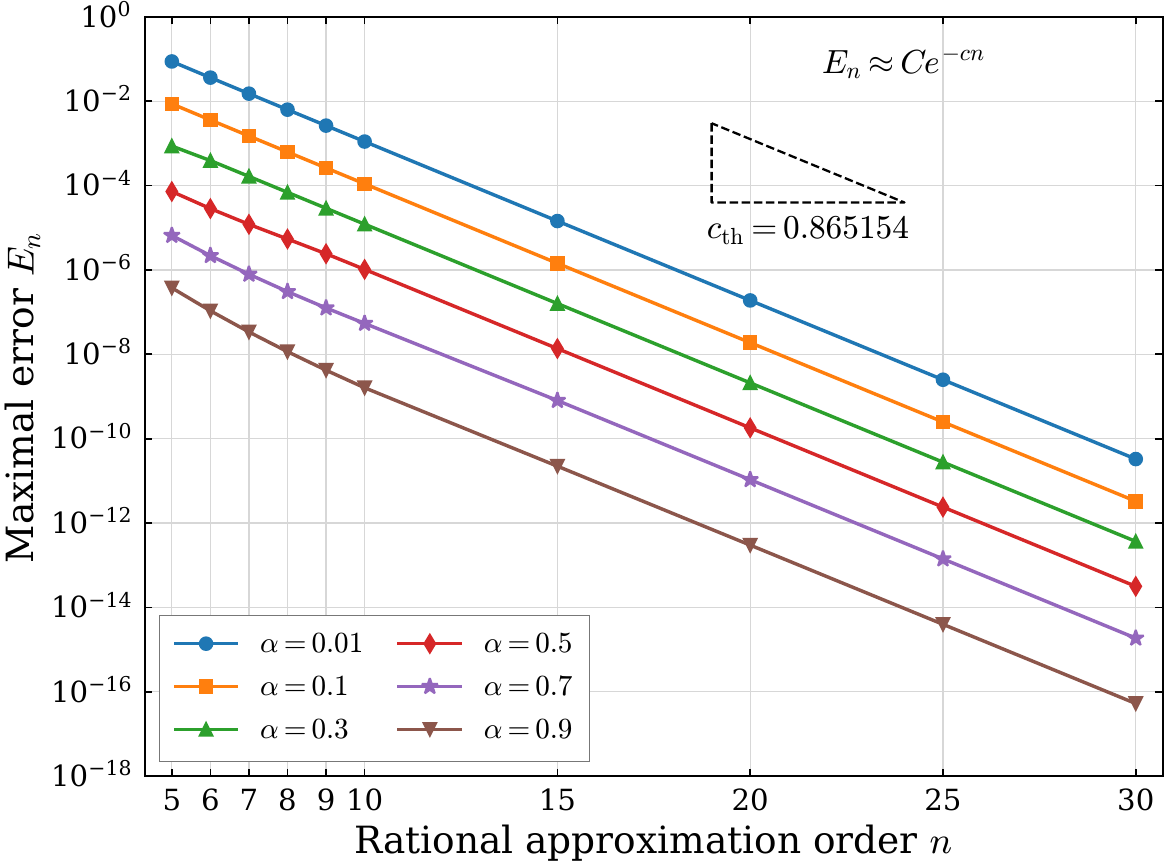}}
\subfigure[$k=\kappa_0^{\alpha}$ with $\kappa_0=18$]{\includegraphics[width=0.48\textwidth]
{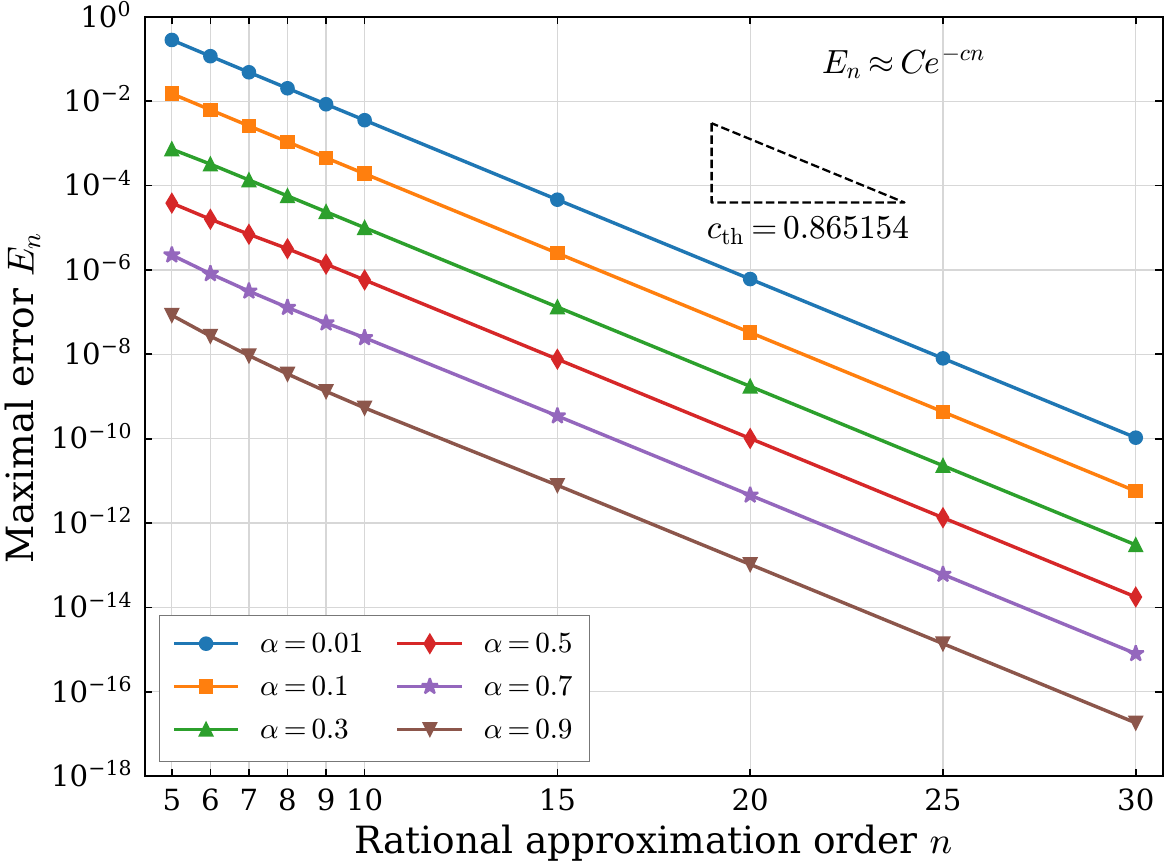}}
\caption{Exponential convergence of rational approximants to $\gG_1$ 
with respect to $n$  with $\lambda_{\min}=2\pi^2$ and $\lambda_{\max}=10^{10}$.
$c_{\rm{th}}$ represents the theoretical convergence rate.}\label{remezr}
\end{figure}

Fig.~\ref{remezr} presents the convergence of the best rational approximants to $\gG_1$ on $[2\pi^2,10^{10}]$,
computed using the Remez algorithm described in the next subsection. 
For all tested values of $\alpha$, the observed exponential decay constants approach the theoretical value
$\pi^2/\ln(4/\sqrt{\Lambda})$ as $n$ increases.

We close this subsection with the uniform boundedness 
of rational approximants $r_n$ at $\lambda_{\min}$.
\begin{lem}\label{bdr}
Let $r_n(x)$ be the optimal rational approximant to $\gG_1(x)$.
Then $|r_n(\lambda_{\min})|$ is bounded by a constant $C$ independent of 
the rational approximation order $n$.
\end{lem}

\begin{proof}
From Lemma~\ref{conv}, we first observe that 
$$|\gG_1(\lambda_{\min}) -r_n(\lambda_{\min})| \lesssim 1,$$
which implies that 
$$0<r_n(\lambda_{\min}) \lesssim 1+|\gG_1(\lambda_{\min})|$$
and the proof is  completed.
 \end{proof}

\subsection{Numerical method to find optimal rational approximants}

We can find optimal rational approximants using interpolation at nodes 
such as rational Fekete's points \cite{bagby_rational,logpot} or
zeros of rational functions solving the Zolotarev's min-max problem \cite{Beckermann}.
As an alternative, the Remez algorithm can be utilized. 
The algorithm proceeds as follows:
for $2n+1$ given control points $\mu_j$ such that 
$$\lambda_{\min}\le \mu_0 < \mu_1 < \cdots <\mu_{2n} \le \lambda_{\max}$$
\begin{enumerate}
\item[(i)]
find $r_n\in \rR_{n}$ and $\lambda$ such that
$$r_n(\mu_j)-\gG_1(\mu_j)=(-1)^j \lambda \ \ \For \  j=0,\ldots,2n,$$
\item[(ii)]
select new control points $\mu_j'$ satisfying
$\lambda_{\min}\le \mu_0' < \mu_1' < \cdots <\mu_{2n}' \le \lambda_{\max}$ 
and 
\baln
\text{sign}(r_n(\mu_j')-\gG_1(\mu_j'))&=-\text{sign}(r_n(\mu_{j+1}')-\gG_1(\mu_{j+1}')),\\
|r_n(\mu_j')-\gG_1(\mu_j')|&\ge \lambda
\ealn
\item[(iii)]
repeat (i) and (ii) until the control points converge to a given tolerance.
\end{enumerate}

This Remez algorithm exhibits more stable performance  
when applied to rational functions $r_n$ expressed in barycentric form,
rather than in the monomial basis \cite{trefethen_barycentric}.  
For given control points 
$$\lambda_{\min}\le \mu_0 < \mu_1 < \cdots <\mu_{2n} \le \lambda_{\max},$$
the step (i) searches the rational approximant of unknown weights $\alpha_j$ and $\beta_j$ in the barycentric representation
$$r_n(x)=\f{\sum_{j=0}^n \f{\alpha_j}{x-\gamma_j}}{\sum_{j=0}^n \f{\beta_j}{x-\gamma_j}},$$
where $\gamma_i=\mu_{2i}$ for $i=0,\ldots,n$.
Here the constraint $\sum_{j=0}^n\alpha_{j}=0$ is required to have $r_n$ in $\rR_n$.
Denoting the remaining control points by $\zeta_i=\mu_{2i+1}$ for $i=0,\ldots,n-1$,
the unknown weights $\alpha_j,\beta_j$ and the error bound parameter $\lambda$
are determined by solving
\bal
r_n(\gamma_i)&=\gG_1(\gamma_i)+\lambda \quad \For i=0,1,\ldots,n,\label{eq1}\\ 
r_n(\zeta_i)&=\gG_1(\zeta_i)-\lambda \quad\For i=0,1,\ldots,n-1,\label{eq2}  \\
0&=\alpha_0+\cdots+\alpha_n. \label{constraint}
\eal
The equations \eqref{eq1} and \eqref{eq2} can be read as
\bal
\alpha_i&=(\gG_1(\gamma_i)+\lambda)\beta_i \quad \For i=0,1,\ldots,n, \label{alpj}\\
\sum_{j=0}^n\f{\alpha_j}{\zeta_i-\gamma_j}
&=(\gG_1(\zeta_i)-\lambda)\sum_{j=0}^n\f{\beta_j}{\zeta_i-\gamma_j} \quad 
\For i=0,1,\ldots,n-1, \label{sumb}
\eal
respectively.
Using \eqref{alpj}, $\alpha_j$ are eliminated from \eqref{sumb} and \eqref{constraint}, 
which results in 
\baln
&\sum_{j=0}^n \f{\gG_1(\zeta_i)-\gG_1(\gamma_j)}{\zeta_i-\gamma_j} \beta_j 
= \lambda\sum_{j=0}^n\f{2}{\zeta_i-\gamma_j}\beta_j \qquad \For i=0,1,\ldots,n-1,\\
&\sum_{j=0}^n(\gG_1(\gamma_j)+\lambda)\beta_j=0.
\ealn
Finally, we have  a generalized eigenvalue problem
\beq\label{eigp}
\mathcal{A}\beta=\lambda \mathcal{B}\beta
\eeq
for $\beta=(\beta_0,\beta_1,\ldots,\beta_n)^{\top}$,
where $\mathcal{A}$ and $\mathcal{B}$ are $(n+1)\times(n+1)$ matrices defined by
$$\mathcal{A}_{i,j}= \left\{\begin{array}{ll}
\f{\gG_1(\zeta_i)-\gG_1(\gamma_j)}{\zeta_i-\gamma_j} &\For i=0,\ldots,n-1 \\
\gG_1(\gamma_j) &\For i=n,
\end{array}\right.
\qquad 
\mathcal{B}_{i,j}=\left\{\begin{array}{ll}
\f{2}{\zeta_i-\gamma_j} &\For i=0,\ldots,n-1,\\
-1 &\For i=n.
\end{array}\right. $$
Among  all eigenpairs $(\lambda, \beta)$ solving the eigenvalue problem \eqref{eigp}, 
we take one associated with a rational function that does not have a pole on the interval
$[\lambda_{\min},\lambda_{\max}]$.

For step (ii), we note that the equation $\gG_1(x)-r_n=0$ has $2n$ distinct zeros $\xi_j$,
for  $j=0,\ldots,2n-1$, with each zero $\xi_j$ lying in the interval $(\mu_j,\mu_{j+1})$.
To find the new set of $2n+1$ control points $\mu_j'$,
we locate the extreme points  of the function $\gG_1(x)-r_n(x)$ within 
the intervals $[\lambda_{\min},\xi_0)$, $(\xi_{2n-1},\lambda_{\max}]$
and  $(\xi_j,\xi_{j+1})$ for $j=0,\ldots, 2n-2$.

\subsection{Convergence of approximate solutions to the fractional Helmholtz equation.}
Let $u^r:=\rr_n(-\Delta)f$ be the approximate solution corresponding 
to the right hand side of \eqref{app} via the rational approximant $\rr_n$ for $\gG$ 
on $I_1=[\lambda_{\min},\lambda_{\max}]$.

\begin{lem}\label{rerror}
Assume that $\lambda_{\max}> k^{2/\alpha}$.
Let $0<\tau<1$ be  the relative truncation error given by \eqref{trunc} 
and $I_1=[\lambda_{\min},\lambda_{\max}]$ be the corresponding spectral interval
on which the rational function $\rr_n$ approximates $\gG$.
Then the error of the approximate solution $u^r$ is given by
\beq\label{rational_outer}
\|u-u^r\|_{L^2(\Omega)} \le\left(Ce^{-n\pi^2/\ln(4/\sqrt{\Lambda})} + \f{\lambda_{\max}^{-\alpha}\tau}
{1-k^2/\lambda_{\max}^{-\alpha}}\right)
\|f\|_{L^2(\Omega)},
\eeq
where $\Lambda$ = $\lambda_{\min}/\lambda_{\max}$.
\end{lem}
\begin{proof}
From Lemma~\ref{conv} we note that 
\beq\label{ineq1}
|\gG_1(\lambda)-r_n(\lambda)|\le C e^{-n\pi^2/\ln(4/\sqrt{\Lambda})}
\eeq
for all $\lambda\in I_1=[\lambda_{\min},\lambda_{\max}]$.

Since both $\gG_1$ and $r_n$ are positive and decreasing for $\lambda\ge\lambda_{\max}$,
the difference satisfies
\beq\label{ineq2}
\baled
|\gG_1(\lambda)-r_n(\lambda)|
&\le \max\{r_n(\lambda_{\max}), \gG_1(\lambda_{\max})\} \\
&\le  Ce^{-n\pi^2/\ln(4/\sqrt{\Lambda})} +\gG_1(\lambda_{\max})
\ealed
\eeq
for $\lambda\ge\lambda_{\max}$.
To estimate  $\gG_1(\lambda_{\max})$, we observe that
\baln
\gG_1(\lambda_{\max}) &=\f{1}{\lambda_{\max}^\alpha - k^2} - \f{k^{2(1-\alpha)/\alpha}}
{\alpha(\lambda_{\max}-k^{2/\alpha})}
\le  (\lambda_{\max}^{\alpha}-k^2)^{-1}
\ealn
for $\lambda_{\max}>k^{2/\alpha}$. It then follows that
\beq\label{geb}
|\gG_1(\lambda)-r_n(\lambda)|\le  Ce^{-n\pi^2/\ln(4/\sqrt{\Lambda})}
+(\lambda_{\max}^{\alpha}-k^2)^{-1}.
\eeq

Consequently, taking \eqref{ineq1}, \eqref{ineq2}, \eqref{geb}, and \eqref{trunc} into account
and using the triangle inequality,
we can show that 
\baln
\|u-u^r\|_{L^2(\Omega)}
&=\|\gG(-\Delta) f - \rr_n(-\Delta)f\|_{L^2(\Omega)}\\
&\le\left(\sum_{j=1}^J |(\gG_1(\lambda_j)-r_n(\lambda_j))f_j|^2\right)^{1/2} 
+\left(\sum_{j=J+1}^\infty |(\gG_1(\lambda_j)-r_n(\lambda_j))f_j|^2\right)^{1/2}\\
&\le (Ce^{-n\pi^2/\ln(4/\sqrt{\Lambda})}+ (\lambda_{\max}^{\alpha}-k^2)^{-1}\tau) \|f\|_{L^2(\Omega)},
\ealn
which completes the proof.
 \end{proof}

\section{Finite element approximations}

In this section, we will study finite element approximations
to $\rr_n(-\Delta)f$.
As discussed earlier, the approximate solution $\rr_n(-\Delta)f$ exhibits
two distinct features, one is  the global oscillatory behavior, 
characteristic of the Helmholtz equation,
and the other is rapidly varying boundary layers induced by singularly perturbed 
reaction-diffusion problems.
It may be natural to apply the adaptive finite element method (AFEM)
to handle accurately both phenomena,  the oscillatory behavior and the boundary layers.
In particular,  AFEM with anisotropic refinement will be discussed for
the components resulting from singularly perturbed reaction-diffusion problems 
base on the framework developed in \cite{verfurth} (istotropic trianganular elements)
and in \cite{kunert05} (anistopropic triangular elements).

To this end, we restrict ourselves to the case where $\Omega$ is a polygonal domain
whose edges are parallel  to the coordinate axis. 
Let $\tT_h$ be a rectangular mesh of $\Omega$,
and $V_h \subset H^1_0(\Omega)$ be the finite element space consisting
of continuous piecewise-bilinear functions with respect to $\tT_h$.
For each element $T\in \tT_h$,  we denote  by $h_{1,T}$ and $h_{2,T}$ its side length  
in the $x_1$- and $x_2$-directions, respectively, and set $h_{\min,T} = \min\{h_{1,T}, h_{2,T}\}$ and $h_{\max,T}=\max\{h_{1,T},h_{2,T}\}$.
Moreover, for any subdomain $\omega$ given by a union of elements in $\tT_h$, 
we define $h_{j,\omega}:=\max_{T\subset \omega} h_{j,T}$ to be the maximal element size 
in $\omega$ in the $x_j$-direction.
Occasionally, we use $h_E$  for the length of the edge $E$ 
and $h_{E,T}^\bot$ for the length of the edge of $T$ perpendicular to $E$.  

In order to allow anisotropic refinement of rectangular elements, 
hanging nodes must be admitted.  
Following \cite{siebert}, we   introduce larger subdomains $\widetilde T$, called {\it{patches}}, 
whose vertices are conforming nodes (non-hanging nodes) only.
Let $\mathcal{M}=\{a_l\}_{l=1}^m$ denote the set of all interior conforming nodes, 
and let $\widetilde \tT_h$ be the collection of patches $\widetilde T$
satisfying following properties : (1) each patch $\TT$ is a union of elements $T\in \tT_h$,
(2) all vertices of $\widetilde T$ are conforming nodes and
(3) the number $n_{\widetilde T}$ of elements $T$ contained in $\widetilde T$ is minimal.
Throughout the sequel, we assume that $n_{\widetilde T}$ is uniformly bounded
for $\widetilde T\in \widetilde\tT_h$.
We further assume that the mesh $\tT_h$ is locally quasi-uniform in each coordinate direction
in the sense that 
$$c h_{i,T}\le h_{i,T'}\le C h_{i,T} \ \ \For i=1,2$$
whenever $T\cap T' \neq \varnothing$.

For each conforming node $a_l$, let $\phi_l$ be the associated nodal basis function, and define
$M_l=\text{supp}(\phi_l)$, which we call a {\it{macro element}} associated with $a_l$.
By construction, $M_l$ is contained in a union of all patches having $a_l$ as a vertex, namely,
$$M_l \subset \displaystyle\bigcup\{\widetilde T\in \widetilde{\tT}_h : a_l \text{ is a vertex of } \TT\}.$$
In particular, $M_l$ intersects only those patches having $a_l$ as a vertex.
Finally,  for each patch $\TT\in \widetilde\tT_h$, we define  the associated {\it{macro patch}} $M_{\TT}$
$$M_{\widetilde T}:=\bigcup_{\substack{a_l\in\mathcal M\\ a_l\text{ is a vertex of }\widetilde T}} M_l.$$

\subsection{Anisotropic adaptive finite element approximation for a singularly perturbed 
reaction-diffusion  problem}\label{singular}
To calculate $\rr_n(-\Delta)f$ via the anisotropic AFEM, 
we begin by studying a single component of $\rr_n(-\Delta)f$ 
represented by a reaction-diffusion problem
\beq\label{pdr}
\baled
-  \Delta u_j +  \kappa_j^2 u_j &=f_j \In \Omega,\\
u_j&=0 \On \Gamma=\partial\Omega,
\ealed
\eeq
where $\kappa_j=\sigma_j^{1/2}$ and $f_j=\nu_j f$.
It is worth noting that anisotropic AFEM with quadrilateral/triangular elements 
has been studied for  Poisson problems in \cite{kunert}  and \cite{siebert}.
For reaction-diffusion problems, \cite{verfurth}  and \cite{kunert05} 
proposed isotropic and anisotropic AFEM with triangular elements, respectively.

Consider the variational problem associated with \eqref{pdr}  
to find $u_j\in H^1_0(\Omega)$ satisfying
\beq\label{sps}
a_j(u_j,v) = (f_j,v)_\Omega \Forall v\in H^1_0(\Omega),
\eeq
where $(\cdotd)_\dD$ represents the $L^2$ inner product on a domain $\dD$ and 
$$a_j(u,v)=(\nabla u, \nabla v)_\Omega+ \kappa_j^2(u,v)_\Omega \quad \text{for }  u, v\in H^1_0(\Omega).$$
Then the finite element  approximant $u_{j,h}$ in $V_h$ is defined as the unique solution to the problem
\beq\label{fems}
a_j(u_{j,h},v_h)=(f_j,v_h)_\Omega \Forall v_h \in V_h.
\eeq

For {\it{a posteriori}} error estimate, we apply the integration by parts in every elements $T$ to obtain
\beq\label{spsv2}
\baled
a_j(u_j-u_{j,h},v)
&=\sum_{T\in \tT_h}\bigg[(f_j +\Delta u_{j,h}- \kappa_j^2u_{j,h},v)_T -
\sum_{E\in \eE_h^i(T)} \la \bn_T\cdot\nabla u_{j,h},v\ra_E \bigg]
\ealed
\eeq
for $v\in H^1_0(\Omega)$, where $\eE_h^i(T)$ is the set of interior edges of $T$ and $\bn_T$ stands for the outward unit
normal vector on $\partial T$.
Sum of two integrals on an interior edge from two neighboring rectangles 
indicates the jump of normal derivatives of the finite element solution $u_h$ along the edge.
Thus introducing the set of interior edges, denoted by $\eE_h^i$,  
the typical {\it{a posteriori}} error estimate  in terms of energy norm on a domain $\dD$ defined by
\beq\label{rdenergy}
\|v\|_{\kappa_j,\dD} = (\|\nabla v\|^2_\dD+\kappa_j^2\| v\|^2_\dD)^{1/2} 
\eeq
is achieved by examining 
the element residual $r_{j,T}$ on $T\in\tT_h$ and jump (edge) residual $r_{j,E}$ on $E\in \eE_h^i$, 
\baln
r_{j,T}&:= f_{j,h}+\Delta u_{j,h} - \kappa_j^2u_{j,h} \in Q^1(T),\\
r_{j,E}&:= [ \bn\cdot\nabla u_{j,h}]=(\bn_{T_1}\cdot\nabla u_{j,h}+\bn_{T_2}\cdot\nabla u_{j,h})  \in Q^1(E),
\ealn
respectively, with $f_{j,h}$ being the $L^2$-projection of $f_j$ onto $Q^1(T)$,
where $T_1$ and $T_2$ are two rectangles sharing the common interior edge $E$.
Here $Q^p(\dD)$ represents the set of polynomials on $\dD$ of degree at most $p$ 
for each variable.
Then the equation \eqref{spsv2} can be written as
\beq\label{simple}
a_j(u_j-u_{j,h},v)=\sum_{T\in \tT_h} \bigg[(r_{j,T},v)_T + (\osc_j(T),v)_T\bigg] - \sum_{E\in \eE_h^i}  \la r_{j,E},v\ra_E
\eeq
where $\osc_j(T):= f_j-f_{j,h}$ represents the higher-order oscillation remainder term  
for the approximant $f_{j,h}$ on $T$.
For a robust residual error estimator (in particular, associated with  $\kappa_j$-robust efficiency error estimate 
in \eqref{rt22}), we introduce  the $\kappa_j$-dependent weights
\beq\label{weight}
\baled
\alpha_{j,T}&=\min\{h_{\min,T}, \kappa_j^{-1}\} \For T\in \tT_h,\\
\alpha_{j,E}&=\min\{(h_{E,T'}^\bot+h_{E,T''}^\bot)/2,\kappa_j^{-1}\} \For E\in \eE_h^i \text{ such that } E=T'\cap T''.
\ealed
\eeq
Here $\alpha_{j,E}$ is independent of the choice of $T$ containing $E$ as an edge and 
$\alpha_{j,E}\sim h_{E,T'}^\bot \sim h_{E,T''}^\bot$ if $\alpha_{j,E}=( h_{E,T'}^\bot+h_{E,T''}^\bot)/2$.
Finally, we define the residual error estimator by
$$\eta_j(T)= \left(\alpha_{j,T}^2\|r_{j,T}\|_T^2 +\f{1}{2}\sum_{E\in \eE_h^i(T)}\alpha_{j,E}
\|r_{j,E}\|_E^2\right)^{1/2}.$$
The choice of the weights $\alpha_{j,T}$ and $\alpha_{j,E}$, which depend on the local mesh size and the reaction coefficient,
is motivated by interpolation error estimates, that can compensate for these weights on elements and edges, respectively,
as  described in Lemma~\ref{interror}.

\subsubsection{Global upper bound of the error with the residual error estimator : Reliability estimate}

To describe this result, we introduce a Cl\'ement type interpolation for $H^1$ functions as follows.
With the $L^2$-projection  $P_l:H^1(M_l)\rightarrow Q^0(M_l)$ 
for the $l$-th conformal node $a_l$ on the macro element $M_l$,
we define  an $H^1$-interpolation  operator $R:H^1(\Omega)\rightarrow V_h$ by
$$R(v) = \sum_{l=1}^m P_l(v)(a_l) \phi_l.$$

Now, the error estimates of the interpolation operator $R$ is presented in the following lemma,
whose proof can be found implicitly in \cite[Theorem~3.5]{siebert}.
\begin{lem}\label{lem2}
Let $\TT$ be a patch in $\widetilde\tT_h$
and $M_{\TT}$ be the associated macro patch of $\TT$.
Then it holds that for $v\in H^1_0(\Omega)$, 
\bal
\|R(v)\|_{\TT}&\lesssim \|v\|_{M_{\TT}}, \label{lem2:eq0}\\
\|v-R(v)\|_{\TT}&\lesssim \sum_{T\subset M_{\TT}}\sum_{\ell=1}^2  
h_{\ell,T}\|\partial_\ell v\|_T, \label{lem2:eq1}\\
\|\partial_i(v-R(v))\|_{\TT}  &\lesssim \sum_{T\subset M_{\TT}} \sum_{\ell=1}^2
\f{h_{\ell,T}}{h_{i,T}}\|\partial_\ell v\|_T. \label{lem2:eq2}
\eal
\end{lem}

The following lemma plays an essential role for the error estimates in terms of the local
energy norm of functions  in a class of $H^1_0(\Omega)$ exhibiting the anisotropic behavior,
\beq\label{assumc}
\sum_{T\in \tT_h} \sum_{\ell=1}^2\f{h_{\ell,T}^2}{h_{\min,T}^2} \|\partial_\ell v\|_T^2 
\lesssim \sum_{T\in\tT_h} \sum_{\ell=1}^2\|\partial_\ell v\|_T^2.
\eeq
Let us denote the class by $\widetilde H^1_0(\Omega)$.
The functions in this class vary mainly in the short direction of anisotropic elements
and are comparatively flat in the long direction.

\begin{lem}\label{interror}
For $v\in \widetilde H^1_0(\Omega)$, it holds that
\bal
\sum_{T\in\tT_h} \alpha_{j,T}^{-2}\|v-R(v)\|_{T}^2 &\lesssim  
\|v\|_{\kappa_j,\Omega}^2,\label{lem2:eq3}\\
\sum_{E\in\eE^i_h} \alpha_{j,E}^{-1}\|v-R(v)\|_E^2 &\lesssim \|v\|_{\kappa_j,\Omega}^2.\label{lem2:eq4}
\eal
\end{lem}
\begin{proof}
\fbox{1} Let us first consider the element error estimate  \eqref{lem2:eq3} 
of the interpolation operator $R$.
When $\alpha_{j,T} = h_{\min,T}$, we use \eqref{lem2:eq1} with a patch $\TT\in \widetilde\tT_h$ containing $T$ to show
\baln
\alpha_{j,T}^{-2}\|v-R(v)\|_T^2 
\le h_{\min,T}^{-2}\|v-R(v)\|_{\TT}^2 
\lesssim \sum_{T'\subset M_{\TT}}\sum_{\ell=1}^2 \f{h_{\ell,T'}^2}{h_{\min,T'}^2}
\|\partial_\ell v\|_{T'}^2.
\ealn
Here we used the fact that $h_{\min,T}\sim h_{\min,T'}$ for $T'\in M_{\TT}$. 
When $\alpha_{j,T}=\kappa_j^{-1}$, we use \eqref{lem2:eq0} with a patch $\TT\in \widetilde\tT_h$ containing $T$  to prove
\baln
\alpha_{j,T}^{-2}\|v-R(v)\|_T^2 \le  \kappa_j^2\|v-R(v)\|_{\TT}^2 \lesssim \kappa_j^2\|v\|_{M_{\TT}}^2.
\ealn
Combining the above two cases gives
\beq\label{lem2:new}
\alpha_{j,T}^{-2}\|v-R(v)\|_T^2  \lesssim \sum_{T'\subset M_{\widetilde T}} \sum_{\ell=1}^2 \f{h_{\ell,T'}^2}{h_{\min,T'}^2}
\|\partial_\ell v\|_{T'}^2 +\kappa_j^2\|v\|_{M_{\widetilde T}}^2.
\eeq

Noting that macro elements are overlapped only finitely many times, 
summing the above two inequalities over all elements under the assumption \eqref{assumc}
yields that
\baln
\sum_{T\in\tT_h}\alpha_{j,T}^{-2}\|v-R(v)\|_T^2
&\lesssim \sum_{T\in\tT_h} \sum_{\ell=1}^2 \f{h_{\ell,T}^2}{h_{\min,T}^2}\|\partial_\ell v\|_T^2
+ \kappa_j^2\|v\|_\Omega^2 
\lesssim \|v\|_{\kappa_j,\Omega}^2.
\ealn

\fbox{2} For  the edge error estimate \eqref{lem2:eq4},
let $\lambda_\iota$, $\iota=1,2,3,4$ be the nodal basis functions at four vertices of 
an element $T$ containing $E$ with the first two nodes on $E$.
Since $\sum_{\iota=1}^4 \lambda_\iota =1$ on $T$, we have
$$\|v-R(v)\|_E \le \sum_{\iota=1}^4 \|\lambda_\iota(v-R(v))\|_E.$$
Now, recall the multiplicative trace inequality for functions $w$ vanishing on the opposite side of $E$
\beq\label{ftc}
\|w\|_E \le \sqrt{2}\|w\|_T^{1/2}\|\partial_E^\bot w\|_T^{1/2}.
\eeq
Here $\partial_E^\bot$ denotes  the derivative  with respect to the direction normal  to $E$.
Indeed, this trace inequality can be achieved in the square reference element
(the same estimate in the triangular element was prove in \cite{verfurth} and 
it can be easily extended to the unit square) and then the scaling argument to the rectangular element $T$
can prove it.
We note that $\lambda_\iota(v-R(v))=0$ for $\iota=1,2$  vanish on the opposite side of $E$
and those for $\iota=3,4$ are zero on $E$.
For $\iota=1,2$, due to \eqref{ftc}
\baln
\|\lambda_\iota(v-R(v))\|_E \lesssim \|\lambda_\iota(v-R(v))\|_T^{1/2}
\|\partial_E^\bot\lambda_\iota(v-R(v))\|_T^{1/2}.
\ealn
Since $|\lambda_\iota|\le1$ and $|\partial_E^\bot \lambda_\iota|\le (h_E^\bot)^{-1}$,
one can show that 
\baln
\|\lambda_\iota(v-R(v))\|_E^2
&\lesssim \|v-R(v)\|_T
\left((h_E^{\bot})^{-1}\|v-R(v)\|_T + \|\partial_E^\bot(v-R(v))\|_T\right)\\
&\lesssim (h_E^\bot)^{-1}\|v-R(v)\|_T^2 +\|v-R(v)\|_T\|\partial_E^\bot(v-R(v))\|_T\\
&\lesssim (h_E^\bot)^{-1}\|v-R(v)\|_T^2 + \alpha_{j,E}^{-1}\|v-R(v)\|_T^2 + \alpha_{j,E}\|\partial_E^\bot(v-R(v))\|_T^2.
\ealn
Therefore,  multiplying it by $\alpha_{j,E}^{-1}$ and using Lemma~\ref{lem2}, we have
\beq\label{edgeest}
\baled
\alpha_{j,E}^{-1}\|\lambda_\iota(v-R(v))\|_E^2
&\lesssim \left(\f{\alpha_{j,T}^2}{h_{E}^\bot\alpha_{j,E}} 
+\f{\alpha_{j,T}^2}{\alpha_{j,E}^2}\right)\alpha_{j,T}^{-2}\|v-R(v)\|_{T}^2
+\sum_{T\subset M_{\TT}}\sum_{\ell=1}^2\f{h_{\ell,T}^2}{h^{\bot2}_{E,T}}\|\partial_\ell v\|_T^2\\
&\lesssim
\alpha_{j,T}^{-2}\|v-R(v)\|_{T}^2 + \sum_{T\subset M_{\TT}}\sum_{\ell=1}^2
\f{h_{\ell,T}^2}{h^{2}_{\min,T}}\|\partial_\ell v\|_T^2.
\ealed
\eeq
Summing along interior edges over all element $T\in \tT_h$,  and
using \eqref{lem2:eq3} and the assumption \eqref{assumc}, we obtain 
$$
\sum_{E\in \eE_h^i} \alpha_{j,E}^{-1}\|v-R(v)\|_E^2 
\lesssim \sum_{T\in\tT_h} \alpha_{j,T}^{-2}\|v-R(v)\|_T^2 + \sum_{T\in \tT_h} \sum_{\ell=1}^2
\f{h_{\ell,T}^2}{h_{\min,T}^2}\|\partial_\ell v\|_T^2
\lesssim \|v\|_{\kappa_j,\Omega}^2,
$$
and the proof is completed.
 \end{proof}

Now, we are ready to provide an {\emph{a posteriori}} error estimate based
on the residual error estimator when the mesh assumption \eqref{assumc} holds.
This theorem  for a single singularly perturbed reaction-diffusion problem is just an auxiliary result,
which will help to understand a similar \emph{a posteriori} error estmate for the combinded solution
with an extended assumption corresponding to \eqref{assumc}.
\begin{thm}\label{upb}
Let $u_j$ and $u_{j,h}$ denote the solutions of the continuous problem \eqref{sps}
and the discrete problem \eqref{fems}, respectively.
Assume that the mesh is aligned with the anisotropic features of the solution $u_j$, 
so that the error $u_j-u_{j,h}$ satisfies \eqref{assumc}.
Then it holds that 
\beq\label{rdreliable}
\|u_j-u_{j,h}\|_{\kappa_j,\Omega} \lesssim 
\left(\sum_{T\in \tT_h} \eta_j(T)^2 +\alpha_{j,T}^2\|osc_j(T)\|_T^2\right)^{1/2}.
\eeq
\end{thm}

\begin{proof}
In \eqref{simple} we take $v=u_j-u_{j,h}$ and use the Galerkin orthogonality 
with its interpolation $R(v)$ to have
\baln
&\|u_j-u_{j,h}\|_{\kappa_j,\Omega}^2 
= a_j(u_j-u_{j,h},v-R(v))\\
&\lesssim \sum_{T\in\tT_h}\bigg[(\|r_{j,T}\|_T + \|\osc_j(T)\|_T)\|v-R(v)\|_T
+\f{1}{2}\sum_{E\in \eE_h^i(T)}\|r_{j,E}\|_E \|v-R(v)\|_E \bigg].
\ealn
Utilizing the Cauchy-Schwarz inequality results in
\baln
\|u_j-u_{j,h}\|_{\kappa_j,\Omega}^2 
&\lesssim \left(\sum_{T\in \tT_h} \bigg[\alpha_{j,T}^2 \bigg(\|r_{j,T}\|_T^2+\|osc_j(T)\|_T^2\bigg) 
+\f{1}{2}\sum_{E\in \eE_h^i(T)}\alpha_{j,E}\|r_{j,E}\|_E^2\bigg]\right)^{1/2}\\
&\qquad\left(\sum_{T\in\tT_h}\bigg[\alpha_{j,T}^{-2}\|v-R(v)\|_T^2 
+ \f{1}{2}\sum_{E\in\eE_h^i(T)} \alpha_{j,E}^{-1}\|v-R(v)\|_E^2\bigg]\right)^{1/2}.
\ealn
As we assume that $v=u_j-u_{j,h}\in \widetilde H^1_0(\Omega)$, 
applying \eqref{lem2:eq3} and  \eqref{lem2:eq4} yields 
\baln
\|u_j-u_{j,h}\|_{\kappa_j,\Omega}^2 \lesssim 
\left(\sum_{T\in \tT_h} \eta_j(T)^2 + \alpha_{j,T}^2\|\osc_j(T)\|_T^2\right)^{1/2}
\|u_j-u_{j,h}\|_{\kappa_j,\Omega},
\ealn
and so the desired estimate \eqref{rdreliable} is obtained.
 \end{proof}

\subsubsection{Local lower bound of the error with respect to the residual error estimator : Efficiency estimate}
The efficiency of the residual error estimator is represented 
as the local lower boundary of error on each element $T\in \tT_h$.
This result is achieved by investigating the element residual error estimator 
$\alpha_{j,T}\|r_{j,T}\|_T$ and the jump (edge) residual error estimator 
$\alpha_{j,E}^{1/2}\|r_{j,E}
\|_E$,
separately.

\vspace{0.5em}
\noindent
\fbox{1} Element residual error estimator:

We first recall the classical bubble function estimates (see e.g., \cite{siebert}), which allow
us to localize residuals and derive scaling bounds.
\begin{lem}\label{bubblet}
For $T\in \tT_h$, let $\psi_T$ be a bubble function defined by  a product of four nodal basis functions
in $T$ normalized such that $\|\psi_T\|_{\infty}=1$
in $H^1_0(T)\cap Q^4(T)$. 
Then it holds that 
\bal
\|\psi_Tr_{j,T}\|_T &\lesssim \|r_{j,T}\|_T, \label{rt1}\\
\|r_{j,T}\|_T &\lesssim (r_{j,T}, \psi_Tr_{j,T})_T^{1/2}, \label{rt11}\\
\|\partial_i(\psi_Tr_{j,T})\|_T &\lesssim  h_{i,T}^{-1}\|r_{j,T}\|_T,\label{rt2}
\eal
\end{lem}

The estimates \eqref{rt1} and \eqref{rt2} gives us 
\beq\label{rt22}
\|\psi_Tr_{j,T}\|_{\kappa_j,T}\lesssim  \alpha_{j,T}^{-1} \|r_{j,T}\|_T.
\eeq

\begin{lem}\label{lenlem}
It holds that
\beq\label{atrt}
\alpha_{j,T}\|r_{j,T}\|_T \lesssim  \|u_j-u_{j,h}\|_{\kappa_j,T} +\alpha_{j,T}\|osc_j(T)\|_T.
\eeq
\end{lem}
\begin{proof}
It can be proved by using the duality argument with the bubble function.
Indeed, from \eqref{simple} with $v=\psi_Tr_{j,T}$, applying \eqref{rt11}, \eqref{rt22}, and \eqref{rt1}
yields,
\baln
\|r_{j,T}\|_T^2 
&\lesssim a_j(u_j-u_{j,h},\psi_Tr_{j,T}) -(\osc_j(T),\psi_Tr_{j,T})_T\\
&\lesssim \alpha_{j,T}^{-1}\|u_j-u_{j,h}\|_{\kappa_j,T} \|r_{j,T}\|_T + \|\osc_j(T)\|_T\|r_{j,T}\|_T,
\ealn
which gives us the desired estimate.
 \end{proof}

\noindent
\fbox{2} Jump(edge) residual error estimator:

Let $E$ be an edge of a rectangle $T \in \tT_h$.
Without loss of generality we can assume that $E$ does not contain a hanging node 
on its interior.  In fact, if there is a hanging node on the interior of $E$,
then one rectangle $T$ is located on one side of $E$ while two rectangles $T_1'$
and $T_2'$ lie on the other side.
In this case, we subdivide the rectangle $T$ into two rectangles $T_1$ and $T_2$
such that that the new edge $E_N$ separating $T_1$ and $T_2$ is perpendicular to $E$.
This subdivision clearly preserves the total $L^2$ norms appearing in the estimate.
Moreover, since $u_{j,h}\in H^1(T)$, 
there is no contribution of the jump residual across the newly created edge $E_N$. 

For an interior edge $E$ let $\omega_E$ be the union of two rectangles $T_1$ 
and $T_2$ containing $E$ as an edge. 
For the jump residual estimate, we need a bubble function associated with the edge $E$ 
in $\omega_E$ as for the element residual.
For the robust convergence rate with respect to the reaction coefficient $\kappa_j$, 
following the idea in \cite{verfurth}, 
a parameter $0<\delta<1$ will be  introduced in the bubble function. 
To this end, let $\hat T=(0,1)^2$ be the reference square containing the sub-rectangle
$\hat T_\delta = (0,1)\times (0,\delta)$.
Define an orientation preserving affine map $F_i:\hat T\rightarrow T_i$ such that 
$F_i(\hat E_S) = E$, where $\hat E_S$ is the bottom edge of $\hat T$. 
For the nodal basis functions $\hat \psi_{\delta,\ell}$, $\ell=1,2$, 
corresponding to two nodes of $\hat E_S$ in $\hat T_\delta$, 
define $\hat\psi_{\delta}=4\prod_{\ell=1}^2\hat\psi_{\delta,\ell}$,
which is a product of two nodal basis functions supported in a
$\delta$-neighborhood of $\hat E_S$ and normalized so that 
it is bounded by one.
Finally, we define the bubble function $\psi_{\delta, E}$ in $H^1_0(\omega_E)$ by
\beq\label{bubble}
\psi_{\delta,E} =\left\{ \begin{array}{ll}
\hat \psi_\delta \circ F_i^{-1}  & \On T_i, \; i=1,2,\\
0 & \On \Omega\setminus\omega_E
\end{array}\right. 
\eeq
vanishing outside the $\delta$-neighborhood of $E$.
The analogous estimates to those in Lemma~\ref{bubblet} are presented in the next lemma, 
which is useful for the estimate related with the jump residual on $E$.

\begin{lem}\label{prel}
Let $\hat T=(0,1)^2$ be the reference square with the bottom edge denoted by $\hat E_S$.
For $\hat r_E\in Q^1(\hat T)$ that has no variance along the normal direction to $\hat E_S$,
it holds that
\bal
\|\hat \psi_\delta \hat r_E\|_{\hat  T}  &\lesssim \sqrt{\delta}\|\hat r_E\|_{\hat E_S}, \label{e1}\\
\|\hat r_E\|_{\hat E_S} &\lesssim  (\hat r_E,\hat \psi_\delta \hat r_E)_{\hat E_S}^{1/2},\label{e2}\\
\|\hat \partial_{1} \hat \psi_\delta \hat r_E\|_{\hat T} &\lesssim  \sqrt{\delta}
\|\hat r_E\|_{\hat E_S}, \label{e3}\\
\|\hat\partial_{2} \hat \psi_\delta \hat r_E\|_{\hat T} &\lesssim  \f{1}{\sqrt{\delta}}
\|\hat r_E\|_{\hat E_S}. \label{e4}
\eal
\end{lem}
\begin{proof}
Let $\chi_\delta$ be the characteristic function for the sub-rectangle $\hat T_\delta$.
Then the inequality \eqref{e1} is trivial since $|\hat\psi_\delta|\le \chi_\delta$.
The inequality \eqref{e2} is a result from the norm equivalence
in the finite dimensional space $Q^1(\hat E_S)$ with the weight function $\hat \psi_\delta$ on $\hat E_S$.
Noting that $|\hat \partial_{1} \hat\psi_\delta|\lesssim \chi_\delta$ 
and $|\hat\partial_{2} \hat\psi_\delta | \le \delta^{-1}\chi_\delta$
and using the norm equivalence in $Q^1(\hat E_S)$ again,
the inequalities\eqref{e3} and \eqref{e4} are obtained by Fubini's theorem.
 \end{proof}

The following lemma  can be proved by Lemma~\ref{prel} and the scaling argument.
\begin{lem}\label{colp}
For  $E\in \eE_h^i$  of length $h_E$, let $T$ be an element containing $E$ as an edge.
For $r_{j,E}\in Q^1(T)$ that has no variance along the normal direction to $E$,
it holds that
\bal
\|\psi_{\delta,E}r_{j,E}\|_T & \lesssim \sqrt{\delta h_{E,T}^\bot}\|r_{j,E}\|_E, \label{ee1}\\
\|r_{j,E}\|_E &\lesssim  (r_{j,E},\psi_{\delta,E}r_{j,E})_E^{1/2},  \label{ee2}\\
\|\partial_E (\psi_{\delta,E}r_{j,E})\|_T &\lesssim \f{\sqrt{\delta h_{E,T}^\bot}}{h_E} 
\|r_{j,E}\|_E,\label{ee3}\\
\|\partial_E^\bot (\psi_{\delta,E}r_{j,E})\|_T &\lesssim \f{1}{\sqrt{\delta h_{E,T}^\bot}}
\|r_{j,E}\|_E, \label{ee4}
\eal
where $\partial_E$ and $\partial_E^\bot$ stand for the tangential and normal derivatives 
with respect to the edge $E$, respectively.
\end{lem}

With an appropriate choice of $\delta$, we have the estimate of the test function  
$\psi_{\delta,E} r_{j,E}$ in the energy norm independent  of  the reaction coefficient $\kappa_j$.
\begin{lem}\label{npsilem}
Let $\delta = 2\alpha_{j,E}/(h_{E,T'}^\bot+h_{E,T''}^\bot)$, where $T'$ and $T''$ 
are elements sharing $E$ as a common edge.
Then it holds that  for $T=T'$ or $T''$
\baln
\alpha_{j,E}^{1/2}\|\psi_{\delta,E}r_{j,E}\|_{\kappa_j,T}
&\lesssim \left(\f{h_{E,T}^\bot}{h_{\min,T}}\right)\|r_{j,E}\|_E.
\ealn
\end{lem}
\begin{proof}
By Lemma~\ref{colp}, we can show that  
\baln
\|\psi_{\delta,E}r_{j,E}\|_{\kappa_j,T} 
&\lesssim \bigg(\f{\sqrt{\delta h_{E,T}^\bot}}{h_E}+ \kappa_j\sqrt{\delta h_{E,T}^\bot}  
+ \f{1}{\sqrt{\delta h_{E,T}^\bot}}\bigg)\|r_{j,E}\|_E.
\ealn
Using the definition of $\delta$ having the property 
$\delta h_{E,T}^\bot\sim \alpha_{j,E}$, it can be shown that 
\baln
\alpha_{j,E}^{1/2}\|\psi_{\delta,E}r_{j,E}\|_{\kappa_j,T}
&\lesssim \bigg( \f{\alpha_{j,E}}{h_E}  + \kappa_j\alpha_{j,E}+ 1\bigg)\|r_{j,E}\|_E
\lesssim \left(\f{h_{E,T}^\bot}{h_{\min,T}}\right)\|r_{j,E}\|_E,
\ealn
which leads the desired inequality.
 \end{proof}

We are now in a position to estimate the jump residual on interior edges 
in the presence of anisotropic mesh refinement.
We assume that the mesh is generated by an anisotropic refinement procedure  such that
\beq\label{anisocond} 
\sum_{E\in \eE_h^i(T)} \left(\f{ h_{E,T}^\bot}{h_{\min,T}}\right)^2 \alpha_{j,E}\|r_{j,E}\|_E^2 
\le C_* \sum_{E\in \eE^i_h(T)} \alpha_{j,E}\|r_{j,E}\|_E^2
\eeq
where $C_*>1$ is a constant independent of the mesh and the rational approximation order.
This condition was introduced in \cite{siebert} for the analysis of Poisson problems on 
anisotropic rectangular meshes.
It can be regarded as a discrete counterpart of \eqref{assumc}.
While \eqref{assumc} characterizes functions whose variation in the long direction is small, 
the condition \eqref{anisocond} enforces that the jump residuals across short edges, which 
correspond to variations in the long direction, are sufficiently small.

\begin{lem}\label{edgelem}
For $T\in \tT_h$, assume \eqref{anisocond}.  
Let $\omega_T$ be a union of $T$ and  all elements in $\tT_h$  that have a common edge with $T$.
Then it holds that
\beq\label{res}
\sum_{E\in \eE^i_h(T)} \alpha_{j,E}\|r_{j,E}\|_E^2 \lesssim \sum_{T'\subset \omega_T}
\|u_j-u_{j,h}\|_{\kappa_j,T'}^2 + \alpha_{j,T'}^2 \|osc_j(T')\|_{T'}^2.
\eeq
\end{lem}
\begin{proof}
For $E\in \eE_h^i(T)$, using \eqref{ee2} we begin with \eqref{simple} for 
$v=\psi_{\delta,E}r_{j,E}$ to have
\baln
\|r_{j,E}\|_E^2&\lesssim \la r_{j,E}, \psi_{\delta,E}r_{j,E}\ra_E= -a_j(u_j-u_{j,h},\psi_{\delta,E}r_{j,E}) \\
\qquad&+\sum_{T'\subset \omega_E} \bigg[(r_{j,T'},\psi_{\delta,E}r_{j,E})_{T'} 
+(\osc_j(T'),\psi_{\delta,E}r_{j,E})_{T'}\bigg],
\ealn
which leads 
\baln
\|r_{j,E}\|_E^2 &\lesssim 
\sum_{T'\subset\omega_E} \bigg[\underbrace{\|u_j-u_{j,h}\|_{\kappa_j,T'}
\|\psi_{\delta,E}r_{j,E}\|_{\kappa_j,T'}}_{:=I_1}\\
&\qquad\qquad+\underbrace{(\|r_{j,T'}\|_{T'} + \|osc_j(T')\|_{T'})\|\psi_{\delta,E}r_{j,E}\|_{T'}}_{:=I_2}\bigg].
\ealn
Using Lemma~\ref{npsilem}, we can estimate $I_1$ as
\beq\label{lll}
\alpha_{j,E}I_1 \lesssim   \left(\f{h^\bot_{E,T'}}{h_{\min,T'}}\right) 
\alpha_{j,E}^{1/2}\|r_{j,E}\|_E \|u_j-u_{j,h}\|_{\kappa_j,T'}.
\eeq
Similarly, noting that $\delta h_{E,T'}^\bot\sim \alpha_{j,E}$ in \eqref{ee1}, we obtain
\beq\label{lln}
\baled
\alpha_{j,E} I_2 &\lesssim  \f{\alpha_{j,E}}{\alpha_{j,T'}}\alpha_{j,E}^{1/2} \|r_{j,E}\|_E 
\bigg(\alpha_{j,T'}\big(\|r_{j,T'}\|_{T'}+\|osc_j(T')\|_{T'}\big)\bigg)\\
&\lesssim \left(\f{h^\bot_{E,T'}}{h_{\min,T'}}\right) \alpha_{j,E}^{1/2} \|r_{j,E}\|_E 
\bigg(\alpha_{j,T'}\big(\|r_{j,T'}\|_{T'}+\|osc_j(T')\|_{T'}\big)\bigg).
\ealed
\eeq
Therefore employing Lemma~\ref{lenlem} and combining \eqref{lll} and \eqref{lln},
we can show that
\beq\label{ree}
\baled
&\alpha_{j,E}\|r_{j,E}\|_E^2 \\
&\lesssim  \sum_{T'\subset \omega_E}  \left(\f{h_{E,T'}^\bot}{h_{\min,T'}}\right)
\alpha_{j,E}^{1/2}\|r_{j,E}\|_E
\bigg(\|u_j-u_{j,h}\|_{\kappa_j,T'}+ \alpha_{j,T'}\|osc_j(T')\|_{T'}\bigg).
\ealed
\eeq
Young's inequality with any positive constant $\gamma$ yields that 
\baln 
\alpha_{j,E}\|r_{j,E}\|_E^2 
&\lesssim\sum_{T'\subset \omega_E} \bigg[\gamma \left(\f{h_{E,T'}^\bot}{h_{\min,T'}}\right)^2
\alpha_{j,E} \|r_{j,E}\|_E^2  \\
&\quad+\f{1}{2\gamma}
\bigg(\|u_j-u_{j,h}\|_{\kappa_j,T'}^2+\alpha_{j,T'}^2\|osc_j(T')\|_{T'}^2\bigg)\bigg].
\ealn
Summing up over all interior edges of $T$ and using the fact that $h_{E,T'}^\bot\sim h_{E,T}^\bot$, 
$h_{\min,T'}\sim h_{\min,T}$ for $T'\subset\omega_T$ gives
\beq\label{combef}
\baled
\sum_{E\subset \eE^i_h(T)} &\alpha_{j,E} \|r_{j,E}\|_E^2  
\le 
\gamma C_0\sum_{E\subset \eE^i_h(T)} \left(\f{h_{E,T}^\bot}{ h_{\min,T}}\right)^2
\alpha_{j,E}\|r_{j,E}\|_E^2  \\
& \quad + \f{C_0}{2\gamma}
\sum_{T'\subset\omega_T}\bigg(\|u_j-u_{j,h}\|_{\kappa_j,T'}^2 +\alpha_{j,T'}^2\|osc_j(T')\|_{T'}^2\bigg)
\ealed
\eeq
for a generic positive constant $C_0$, from which  together with the assumption \eqref{anisocond}
it follows that
\baln
\sum_{E\subset \eE^i_h(T)} \alpha_{j,E} \|r_{j,E}\|_E^2  
&\le \gamma C_*C_0\sum_{E\subset \eE_h^i(T)} \alpha_{j,E}\|r_{j,E}\|_E^2 \\
&\quad+ \f{C_0}{2\gamma }\sum_{T'\subset\omega_T}\bigg(\|u_j-u_{j,h}\|_{\kappa_j,T'}^2 
+\alpha_{j,T'}^2\|osc_j(T')\|_{T'}^2\bigg).
\ealn
Taking small $\gamma$ such that $\gamma C_*C_{0} <1/2$, we have the desired inequality \eqref{res}.

 \end{proof}

Finally, we can get a local lower bound for the error, including the oscillation term, by combining 
\eqref{atrt} and \eqref{res} as in the next theorem.
\begin{thm}
For $T\in \tT_h$, assume \eqref{anisocond}.  
Let $\omega_T$ be a union of $T$ and all elements in $\tT_h$ that have a common edge with $T$. 
Then it holds that
$$
\eta_j(T)
\lesssim \left(\sum_{T'\subset \omega_T}\|u_j-u_{j,h}\|_{\kappa_j,T'}^2+ 
\alpha_{j,T'}^2\|osc_j(T')\|_{T'}^2\right)^{1/2}.
$$
\end{thm}
As mentioned in the paragraph above Theorem~\ref{upb}, this is also an auxiliary result for a single singularly 
perturbed reaction-diffusion problem.
We will present the efficiency error estimate for the combined solution under an extended mesh assumption 
for \eqref{anisocond} in the subsection \ref{sec:combined_afem}.

\subsection{Adaptive finite element approximation for the Helmholtz equation}\label{helm_afem}

One of the main components of the solution $\rr_n(-\Delta)f$ is the solution to the Helmholtz problem
\beq\label{helmp}
\baled
-\Delta u_0 - \kappa_0^{2}u_0 &=  f_{0} \In \Omega, \\
u_0 &= 0 \On \Gamma,
\ealed
\eeq
where $\kappa_0=k^{1/\alpha}$ and $f_0=k^{2(1-\alpha)/\alpha}\alpha^{-1} f$. 
In contrast to singularly perturbed reaction-diffusion problems, the Helmholtz equation is indefinite and its solution 
exhibits global oscillatory  behavior with wavelength of order $\kappa_0^{-1}$.  
This leads to significant differences in both the approximation properties of finite element methods and the design of 
\textit{a posteriori} error estimators.

The variational problem corresponding to \eqref{helmp} is to find $u\in H^1_0(\Omega)$ such that  
\beq\label{helmv}
a_0(u_0,v) := (\nabla u_0,\nabla v)_\Omega - \kappa_0^2(u_0,v)_\Omega  = (f_0,v)_\Omega
\quad\text{for all } v\in H^1_0(\Omega),
\eeq
and  {\emph{a posteriori}} error is measured in the energy norm
$$\|v\|_{\kappa_0,\Omega}^2 := \|\nabla v\|_\Omega^2 + \kappa_0^2\|v\|_\Omega^2.$$

The bilinear form $a_0(\cdotd)$ is not coercive but satisfies a G\r{a}rding inequality.
Assuming that $\kappa_0^2$ is not an eigenvalue of the Dirichlet Laplacian on $\Omega$, the corresponding continuous problem
is uniquely solvable by the Fredholm alternative theorem. 
For the finite element problem
\beq\label{helmfe}
a_0(u_{0,h},v_h) = ( f_0,v_h)_\Omega  \quad\text{for all } v_h\in V_h,
\eeq
stability requires the resolution condition
\beq\label{helmres}
\kappa_0 h_{\max,T} \lesssim 1 \quad \text{for all } T\in\mathcal{T}_h.
\eeq
In the practically relevant high-frequency regime $\kappa_0 \gg 1$, the stronger \emph{pollution-free} condition 
$\kappa_0^{3/2}h_{\max,T}\lesssim 1$
is needed to control the pollution error. see, e.g., \cite{IB95}.

For each element $T\in\mathcal{T}_h$ define the element residual and edge-jump residual by
\begin{align}
r_{0,T} &:= f_{0,h} + \Delta u_{0,h} + \kappa_0^2 u_{0,h} \; \in \; Q^1(T), \label{helm_rT}\\
r_{0,E} &:= [\bn\cdot\nabla u_{0,h}]  \;\in\; Q^1(E). \label{helm_rE}
\end{align}
The local error indicator is defined by
\beq\label{helm_est}
\eta_0(T)^2  := \alpha_{0,T}^2 \| r_{0,T}\|_T^2
    +\f{1}{2}\sum_{E\in \eE_h^i(T)}  \alpha_{0,E}\| r_{0,E}\|_E^2,
\eeq
where $\alpha_{0,T}=\min\{h_{\min,T}, \kappa_0^{-1}\}$ and 
$\alpha_{0,E}=\min\{(h_{E,T'}^\bot+h_{E,T''}^\bot)/2,\kappa_0^{-1}\}$
with $T'$ and $T''$ two neighboring rectangles in $\tT_h$ sharing the edge $E$.
In addition, the oscillation error of the source term $f_0$ on $T$ is denoted by
$$\osc_{0}(T)=f_0-f_{0,h}.$$

Note that, in the standard setting where only a single Helmholtz problem is considered, the scaling is based on 
$h_T=h_{\max,T}\sim h_{\min,T}$, rather than on an anisotropic weight, since the Helmholtz solution is oscillatory in all 
directions in general, and there is no preferred direction of variation in the interior. 
Moreover, the weights $\alpha_{0,T}$ and $\alpha_{0,E}$ are defined independently of the wavenumber $\kappa_0$, 
in contrast to those for the reaction-diffusion problems, since the mesh resolution condition \eqref{helmres} 
for the Helmholtz equation requires $h_T\lesssim\kappa_0^{-1}$.
In the present setting, however, the Helmholtz equation is solved on the same mesh as possibly singularly perturbed 
reaction-diffusion problems, and the mesh may therefore be strongly anisotropic. 
We consequently need to account for anisotropy in the treatment of the Helmholtz component as well. 
Accordingly, we define the weights for the Helmholtz equation as above, incorporating the anisotropic mesh sizes,
and retaining the same wavenumber-dependent form used for the other components. 
Although, in view of the resolution condition \eqref{helmres}, an explicit dependence of the Helmholtz residual weights on 
the wavenumber is not necessary, we retain this form to maintain a unified notation for all components.

Due to the lack of the coercivity of the Helmholtz equation, a reliability estimate requires additional machinery 
beyond that used for the reaction-diffusion problems.
The essential ingredient,  as developed in \cite{sauter_dofler}
(with $C_b=0,\theta=2,\gamma=1$ there), is a duality argument based on the following assumptions :
\begin{itemize}
\item
The dual problem with given $g\in L^2(\Omega)$
$$a_0(v,z)=(v, \kappa_0^2 g)_\Omega \For v\in H^1_0(\Omega)$$
has a unique solution $z\in H^1_0(\Omega)$ satisfying
$$\|z\|_{\kappa_0,\Omega}\le C_{st}(\kappa_0) \|\kappa_0 g\|_{\Omega},$$
where $C_{st}(\kappa_0)>0$ depends only on $\Omega$ and $\kappa_0$.
We denote the corresponding solution operator by  $Q_{\kappa_0}:L^2(\Omega)\rightarrow H^1_0(\Omega)$,
i.e., $z=Q_{\kappa_0}(\kappa_0^2g)$.
\item 
The finite element space $V_h$ satisfies the approximation property
\beq\label{appcond}
\sup_{0\neq g\in L^2(\Omega)}\inf_{v_h\in V_h}\frac{\|Q_{\kappa_0}(\kappa_0^2 g)-v_h\|_{\kappa_0,\Omega}}{\|\kappa_0 g\|_\Omega}
=C_{app}<1/4.
\eeq
\end{itemize}
The first assumption  follows from the unique solvability of the continuous dual problem when $\kappa_0^2$ is not a Dirichlet 
eigenvalue. The second assumption is reasonable provided that  the initial mesh is sufficiently fine.

Under these two assumptions, the authors in \cite{sauter_dofler} establish 
an \emph{a posteriori} error estimate for the Helmholtz equation with  Dirichlet-to-Neumann 
or Robin boundary conditions  on quasi-uniform meshes,
\beq\label{helm_upper}
\|u_0 - u_{0,h}\|_{\kappa_0,\Omega} \leq C_0(\kappa_0) \left(\sum_{T\in\mathcal{T}_h}\eta_0(T)^2
+ \alpha_{0,T}^2\|\osc_{0}(T)\|_T^2\right)^{1/2},
\eeq
where the reliability constant $C_0(\kappa_0)$ depends explicitly on $\kappa_0$ , 
in contrast to the parameter-robust estimate for the reaction-diffusion  problems.
The corresponding the local efficiency estimate
\beq\label{helm_lower}
\eta_0(T) \lesssim \left(\sum_{T'\subset\omega_T} \|u_0-u_{0,h}\|_{\kappa_0,T'}^2
+ \alpha_{0,T'}^2\|\osc_{0}(T')\|_{T'}^2\right)^{1/2}
\eeq
holds with a constant independent of $\kappa_0$.

These estimates do not directly apply to the anisotropic meshes considered here.
Instead, we impose a mesh compatibility assumption on the collection of component errors,
accounting for their direction variation in the combined solution, 
we can develop the error estimates for the combined solution including the Helmholtz component 
and possibly singularly perturbed reaction-diffusion components.
We do this in the next subsection.

\subsection{Anisotropic adaptive finite element approximation for the
combined problem}\label{sec:combined_afem}

We now bring together the analyses of Sections~\ref{singular} and~\ref{helm_afem}
to describe the complete adaptive strategy for the full approximate solution
\beq\label{full_approx}
  u_h := u_{0,h} + \sum_{j=1}^{n}u_{j,h},
\eeq
where $u_{0,h}$ and $u_{j,h}$, $j=1,\ldots,n$ are the solutions to the Helmholtz equation \eqref{helmfe}, 
and the reaction-diffusion problem \eqref{fems}, respectively.

All components share the same source function $f$, with component-dependent scaling determined by $\nu_j$. 
Noting that the corresponding scaled energy norm  is given by $\nu_j^{-1/2}\|\cdot\|_{\kappa_j,\Omega}$, 
we define the combined error estimator by
$$\eta^2:=\sum_{j=0}^n\nu_j^{-1}\eta_j^2 \quad  \text{with }  \eta_j^2:=\sum_{T\in\mathcal T_h}\eta_j(T)^2$$
to account for this scaling. Equivalently,
$$\eta^2=\sum_{T\in \tT_h} \eta(T)^2 \quad \text{with } \eta(T)^2:=\sum_{j=0}^n\nu_j^{-1}\eta_j(T)^2.$$
For each source function $f_j$ for $j=0,\ldots,n$, we define the data oscillation by
$$\osc_j^2=\sum_{T\in\tT_h}\alpha_{j,T}^2\|\osc_j(T)\|_T^2.$$
Using the same normalization, the combined data oscillation is  defined by
$$\osc^2=\sum_{j=0}^n\nu_j^{-1}\osc_j^2.$$

Let $\hH:=(H^1_0(\Omega))^{n+1}$ be the space of $V:=(v_0,v_1,\ldots,v_n)$ 
equipped with the energy norm  associated with the componentwise scaling
$$\|V\|_{\hH}^2:=\sum_{j=0}^n \nu_j^{-1}\|v_j\|_{\kappa_j,\Omega}^2,$$
and $\hH_h=(V_h)^{n+1}$ be the finite element subspace of $\hH$.
To account for the anisotropic approximation of the combined solution obtained by adding all components $u_{j}$, 
we introduce the class
$$\widetilde \hH =\left\{ V\in \hH \ : \ \sum_{j,T,\ell} \nu_j^{-1}\f{h_{\ell,T}^2}{h_{\min,T}^2}
\|\partial_\ell v_j\|_T^2 \le C \sum_{j, T,\ell } \nu_j^{-1}\|\partial_\ell v_j\|_T^2\right\},$$
where $C$ is a generic constant independent of mesh aspect ratio and $n$, and
$\sum_{j,T,\ell}$ denote the sum for the indicated indices over
the index ranges, $j=0,\ldots n$, $T\in \tT_h$, and $\ell=1,2$.
The residual error estimator is designed to identify regions in which a reaction-diffusion component exhibits strong 
directional variation and anisotropic refinement is therefore appropriate. 
In particular, when $T$ is strongly anisotropic, the factor ${h_{\ell,T}^2}/{h_{\min,T}^2}$ requires the derivative 
in the long  direction to be sufficiently small relative to that in the short direction. 
The directional variation of each component is weighted by its scaling factor $\nu_j^{-1}$ through the term
$\nu_j^{-1} \|\partial_\ell v_h\|_T^2$, which measure the contribution  of the $j$-th component  
to the diffusive part of the energy. 
Since the condition is imposed on  the sum of these weighted componentwise contributions, 
the dominant anisotropy  may be associated with only a subset of the solution components. 
Consequently, the adaptive procedure can refine anisotropically in regions where the weighted directional variation
of the reaction-diffusion component is significant, 
while elements whose error is dominated by the Helmholtz component are not forced to 
become anisotropic merely because of the boundary layers present in other components.

\begin{lem}\label{comblem}
Let $R:\mathcal H\to\mathcal H_h$ denote the componentwise interpolation operator. 
For every $V=(v_0,\ldots,v_n)\in\widetilde{\mathcal H}$, the following estimates hold:
\bal
\sum_{j=0}^n\sum_{T\in\tT_h} \nu_j^{-1}\alpha_{j,T}^{-2} \|v_j-R(v_j)\|_T^2
&\lesssim  \|V\|_{\hH}^2,  \label{sv} \\
\sum_{j=0}^n\sum_{E\in\eE_h^i} \nu_j^{-1}\alpha_{j,E}^{-1} \|v_j-R(v_j)\|_E^2
&\lesssim \|V\|_{\hH}^2. \label{se}
\eal
\end{lem}
\begin{proof}
For the volume terms, the interpolation estimate established in \eqref{lem2:new} gives
$$ \alpha_{j,T}^{-2} \|v_j-R(v_j)\|_T^2 \lesssim \sum_{T'\subset M_{\widetilde T}}  \sum_{\ell=1}^2
\frac{h_{\ell,T'}^2}{h_{\min,T'}^2} \|\partial_\ell v_j\|_{T'}^2 + \kappa_j^2\|v_j\|_{M_{\widetilde T}}^2 .
$$
Summing over all elements and using the bounded overlap of the element patches, we obtain
$$
\sum_{j=0}^n\sum_{T\in\tT_h} \nu_j^{-1}\alpha_{j,T}^{-2} \|v_j-R(v_j)\|_T^2 
\lesssim  \sum_{j,T,\ell} \nu_j^{-1}\f{h_{\ell,T}^2}{h_{\min,T}^2} \|\partial_\ell v_j\|_T^2 
+ \sum_{j=0}^n \nu_j^{-1}\kappa_j^2\|v_j\|_\Omega^2,
$$
Since $V\in\widetilde{\mathcal H}$, we have

\beq\label{rbt}
\sum_{j=0}^n\sum_{T\in\tT_h} \nu_j^{-1}\alpha_{j,T}^{-2} \|v_j-R(v_j)\|_T^2 
\lesssim  \sum_{j=0}^n \nu_j^{-1}\left(\|\nabla v_j\|_\Omega^2+ \kappa_j^2\|v_j\|_\Omega^2 \right)
\lesssim \|V\|_{\mathcal H}^2.
\eeq

For the edge terms, let $E\in\eE_h^i$ and let $T$ be an element having $E$ as an edge. 
As done for \eqref{edgeest} using the trace estimate,
$$
\alpha_{j,E}^{-1}\|v_j-R(v_j)\|_E^2 \lesssim \alpha_{j,T}^{-2}\|v_j-R(v_j)\|_T^2 +
\sum_{T'\subset M_{\widetilde T}} \sum_{\ell=1}^2 \frac{h_{\ell,T'}^2}{h_{\min,T'}^2} \|\partial_\ell v_j\|_{T'}^2.
$$
Summing over all interior edges, using the bounded overlap of the element patches, 
the interpolation error estimate \eqref{rbt} in elements, 
and the defining property of $\widetilde{\mathcal H}$, yields 
\baln
\sum_{j=0}^n\sum_{E\in\eE_h^i} \nu_j^{-1}\alpha_{j,E}^{-1} \|v_j-R(v_j)\|_E^2 
&\lesssim \sum_{j=0}^n\sum_{T\in\tT_h} \nu_j^{-1}\alpha_{j,T}^{-2} \|v_j-R(v_j)\|_T^2 \\
&+ \sum_{j,T,\ell} \nu_j^{-1}\frac{h_{\ell,T}^2}{h_{\min,T}^2} \|\partial_\ell v_j\|_T^2 
\lesssim \|V\|_{\mathcal H}^2.
\ealn
which completes the proof.
 \end{proof}

Now, the main result is a robust residual-based anisotropic \emph{a posteriori} error estimate for the 
collection of Helmholtz and reaction-diffusion problems, which accounts for their different parameter-dependent and 
directional scales, including  an estimate for the total $L^2$-norm error.

\begin{thm}\label{thm:combined}
Assume that $\kappa_0^2=k^{2/\alpha}$ is not a Dirichlet eigenvalue, and 
the initial mesh satisfies \eqref{appcond} and $\kappa_0h_{\max,T}\lesssim 1$ for all $T\in\tT_h$.  
Let $u^r$ be the rational approximate solution obtained by $u^r=\rr_n(-\Delta)f$
with the component function $U^r=(u_0^r,u_1^r,\ldots,u_n^r)\in \hH$.
Let $u_h^r$ be the finite element approximate solution given by \eqref{full_approx} 
with the corresponding component finite element function $U_h^r=(u^r_{0,h},u^r_{1,h},\ldots,u^r_{n,h})\in \hH_h$.
Assume further that the mesh is aligned with the boundary layers in such a way that the error 
$E:=U^r-U_h^r=(e_0,\ldots,e_n)$ belongs to  $\widetilde \hH$. 
Then it holds that 
\beq\label{combined_upper}
\|E\|_{\hH} \lesssim   (\eta^2 + osc^2)^{1/2},
\eeq
and 
$$\|u^r-u^r_h\|_{\Omega}\lesssim (\eta^2+osc^2)^{1/2}.$$
In addition, if $u$ is the solution to the problem \eqref{main} , then the total error satisfies
\beq\label{total_error}
\|u-u_h^r\|_{\Omega}\le \left(Ce^{-n\pi^2/\ln(4/\sqrt{\Lambda})} +
\f{\lambda_{\max}^{-\alpha}\tau}{1-(\kappa_0^2/\lambda_{\max})^\alpha}\right)\|f\|_\Omega + C(\eta^2 + osc^2)^{1/2}
\eeq
under the assumptions of Lemma~\ref{rerror}.
\end{thm}
\begin{proof}
We first consider the $L^2$-norm error estimate of the Helmholtz equation.
Let $z=Q_{\kappa_0}(\kappa_0^2 e_0)$ be the solution to  the adjoint problem for the Helmholtz equation solving
\baln
(v,\kappa_0^2 e_0)_\Omega=a_0(v,z)  \For v\in H^1_0(\Omega).
\ealn
Taking $v=e_0$ and employing the Galerkin orthogonality with any $z_h\in V_h$ yields that 
$$\kappa_0^2\|e_0\|_{\Omega}^2  =  a_0(e_0,z-z_h)\le \|e_0\|_{\kappa_0,\Omega}\|z-z_h\|_{\kappa_0,\Omega}.$$
We take the infimum for $z_h$ over $V_h$ in the above inequality and use \eqref{appcond} to have
$$\kappa_0^2\|e_0\|_{\Omega}^2  \le 1/4\|e_0\|_{\kappa_0,\Omega}\|\kappa_0 e_0\|_{\Omega},$$
which implies
\beq\label{ko}
\kappa_0\|e_0\|_\Omega \le 1/4 \|e_0\|_{\kappa_0,\Omega}.
\eeq

On the other hand, 
using the Galerkin orthogonality, Lemma~\ref{comblem} and \eqref{ko}, we show that 
\baln
\|E\|_{\hH}^2 
&= \sum_{j=0}^n \nu_j^{-1}a_j(e_j,e_j)+ 2\nu_0^{-1}\kappa_0^2\|e_0\|_{\Omega}^2
=\sum_{j=0}^n \nu_j^{-1}a_j(e_j, e_j-R(e_j)) + 2\nu_0^{-1}\kappa_0^2\|e_0\|_{\Omega}^2\\
&\lesssim\left(\sum_{j=0}^n\sum_{T\in \tT_h} \nu_j^{-1}\bigg[\alpha_{j,T}^2(\|r_{j,T}\|^2_T+\|\osc_j(T)\|_T^2) 
+ \f{1}{2}\sum_{E\in \eE^i_h(T)}\alpha_{j,E}\|r_{j,E}\|_E^2\bigg]\right)^{1/2}\\
&\qquad\cdot\left(\sum_{j=0}^n\sum_{T\in \tT_h}\nu_j^{-1}\bigg[ \alpha_{j,T}^{-2}\|e_j-R(e_j)\|_T^2 
+\f{1}{2}\sum_{E\in \eE_h^i(T)} \alpha_{j,E}^{-1}\|e_j-R(e_j)\|_E^2\bigg]\right)^{1/2}\\
&\quad\quad+2\nu_0^{-1}\kappa_0^2\|e_0\|_{\Omega}^2\\
&\lesssim \left(\sum_{j=0}^n \nu_j^{-1}(\eta_j^2 +\osc_j^2)\right)^{1/2}
\|E\|_{\hH} + \f{1}{8}\nu_0^{-1}\|e_0\|_{\kappa_0,\Omega}^2.
\ealn
Therefore, we obtain that
$$
\|E\|_{\hH}^2\lesssim \sum_{j=0}^n \nu_j^{-1}(\eta_j^2 +\osc_j^2) =\eta^2+\osc^2,
$$
which is  the energy norm estimate \eqref{combined_upper} of the finite element error for the rational approximant.

Next, the $L^2$-norm estimate for the error of the rational approximant $u^r$ is obtained by
the triangle inequality, Cauchy-Schwarz inequality, 
and Lemma~\ref{bdr}
\baln
&\|u^r-u^r_h\|_\Omega^2 
\le \left(\sum_{j=0}^n \|e_j\|_{\Omega}\right)^2
\le \left(\sum_{j=0}^n\f{\nu_j}{\lambda_{\min}+\sigma_j}\right)
\left(\sum_{j=0}^n \f{\lambda_{\min}+\sigma_j}{\nu_j}\|e_j\|_{\Omega}^2\right)\\
&\le \left|\f{\nu_0}{\lambda_{\min}+\sigma_0} +r_n(\lambda_{\min})  \right|
\left(\sum_{j=0}^n \nu_j^{-1}(\|\nabla e_j\|_\Omega^2 +\kappa_j^2\|e_j\|_{\Omega}^2)\right)
\lesssim \eta^2 +\osc^2.
\ealn

Finally, combining it with the result in Lemma~\ref{rerror} yields \eqref{total_error},
which completes the proof.

 \end{proof}

Analogously to \eqref{anisocond} imposed for a single singularly perturbed reaction-diffusion problem, 
we assume that the anisotropic mesh  satisfies the following compatibility condition with the combined residual 
contributions :
\beq\label{anisocond2}
\sum_{j=0}^n\sum_{E\in \eE_h^i(T)}  \left(\f{h_{E,T}^\bot}{h_{\min,T}}\right)^2\nu_j^{-1}\alpha_{j,E}\|r_{j,E}\|_E^2
\le C_* \sum_{j=0}^n\sum_{E\in \eE_h^i(T)} \nu_j^{-1}\alpha_{j,E}\|r_{j,E}\|_E^2,
\eeq
where  $C_*>1$ is a generic positive constant independent of the mesh size and rational approximation order.

Now, noticing that the Helmholtz equation also satisfies \eqref{atrt} and \eqref{combef},
the combined version of Lemma~\ref{lenlem} and Lemma~\ref{edgelem} can be obtained 
by adding element residuals  \eqref{atrt} and edge residuals \eqref{combef}  from all components for $j=0,\ldots,n$,
and using the assumption \eqref{anisocond2}.
\begin{lem}\label{lempt}
For $T\in \tT_h$, assume \eqref{anisocond2}. Let $\omega_T$ be a union  of $T$ and all elements in $\tT_h$ that
have a common edge with $T$. Then it holds that 
\baln
\sum_{j=0}^n \nu_j^{-1}\alpha_{j,T}^2\|r_{j,T}\|_T^2 &\lesssim \sum_{j=0}^n\nu_j^{-1}\left(\|e_j\|_{\kappa_j,T}^2 + 
\alpha_{j,T}^2\|osc_j(T)\|_T^2\right),\\
\sum_{j=0}^n\sum_{E\in \eE_h^i(T)} \nu_j^{-1}\alpha_{j,E}\|r_{j,E}\|_E^2 &\lesssim
\sum_{j=0}^n \sum_{T'\subset \omega_T} \nu_{j}^{-1}\left(\|e_j\|_{\kappa_j,T'}^2+ 
\alpha_{j,T'}^2\|osc_j(T')\|_{T'}^2\right).
\ealn
\end{lem}

The mesh compatibility condition \eqref{anisocond2} motivates the following directional refinement criterion.
For an element $T\in\mathcal{T}_h$ with one pair of parallel sides $\{E_x\}$ of length $h_x$ oriented in the $x$-direction and 
the other pair $\{E_y\}$ of length $h_y$ oriented the $y$-direction, define the jump contributions associated with
the two coordinate directions by
\beq\label{Ja_Jb}
  J_x(T) := \sum_{j=0}^n\sum_{E_y} h_x^2\, \nu_j^{-1}\alpha_{j,E_y}\,\|r_{j,E_y}\|_{E_y}^2,
  \qquad
  J_y(T) := \sum_{j=0}^n\sum_{E_x} h_y^2 \,\nu_j^{-1} \alpha_{j,E_x}\,\|r_{j,E_x}\|_{E_x}^2,
\eeq
where $\alpha_{j, E_x}=\min\{(h_{y,T}+h_{y,T'})/2,\kappa_j^{-1}\}$ and 
$\alpha_{j,E_y}=\min\{(h_{x,T}+h_{x,T'})/2,\kappa_j^{-1}\}$
for $E_x\in \eE_h^i$ such that $E_x=T\cap T'$ and for $E_y\in \eE_h^i$ analogously.  
Thus, $J_x(T)$ measures the residual contributions across the edges normal to the $x$-direction, 
whereas $J_y(T)$ measures those across  the edges normal to the $y$-direction.

For a given anisotropy constant $C_{\rm an}>1$, we adopt the following refinement rule :
assuming that $T$ is an element which is marked for refinement by the D\"ofler marking strategy \cite{dorfler}
to determine a set $\mathcal{N}$ of elements satisfying
\beq\label{dofler}
\sum_{T\in\mathcal{N}} \sum_{j=0}^n\nu_j^{-1}\eta_j(T)^2\ge\theta \sum_{T\in\tT_h} \sum_{j=0}^n\nu_j^{-1}\eta_j(T)^2,
\eeq
\begin{itemize}
  \item if $J_x(T) > C_{\rm an}\,J_y(T)$: bisect the sides $E_x$, thereby refining in the $x$-direction and
    producing elements that are \emph{shorter} in the $x$-direction.
  \item If $J_y(T) > C_{\rm an}\,J_x(T)$: bisect the sides $E_y$, thereby refining in the $y$-direction and
    producing elements that are \emph{shorter} in the $y$-direction.
  \item Otherwise ($J_x\approx J_y$): when two contributors are compatible, refine in both directions.
\end{itemize}
Following the directional equilibration strategy in \cite{siebert}, this criterion aims to balance the contributions
$J_x(T)$ and $J_y(T)$. 
If these contributions satisfy $J_x(T)\le\beta J_y(T)$ and $J_y(T)\le\beta J_x(T)$ on every element 
with $\beta$ independent of the mesh size, element aspect ratios, and rational approximation order, 
then \eqref{anisocond2} holds with $C_*\le 1+\beta$. 
The efficiency estimates below are conditional on \eqref{anisocond2}. 
The directional refinement rule is motivated by this sufficient balance condition.

Finally, we can achieve the combined local lower bound by adding the estimates in Lemma~\ref{lempt} 
from all components for $j=0,\ldots,n$.
\begin{thm}\label{thm:combined_lower}
Under the assumptions of Theorem~\ref{thm:combined} and the mesh assumption \eqref{anisocond2}, for $\omega_T$,
the union of $T$ and elements sharing an edge with $T$,
\beq\label{combined_lower}
\eta(T)^2 \lesssim   \sum_{j=0}^n\sum_{T'\subset\omega_T}\nu_j^{-1}
  \left(\|e_j\|_{\kappa_j,T'}^2 + \alpha_{j,T'}^2 \|osc_j(T')\|_{T'}^2\right).
\eeq
\end{thm}

\section{Numerical Experiments}

We examine the rational approximation and finite element discretization of the fractional Helmholtz equation
$$(-\Delta)^\alpha u -k^2u =f \In \Omega=(0,1)^2$$
with  $f(x,y)=\sin(\pi y)$ and $k=\kappa_0^\alpha$.
We choose $\kappa_0=0.25$ and  $18$,  and focus on  $\alpha \in\{0.01, 0.1, 0.3, 0.7\}$
and rational approximation orders $n=5, 8$.
The first wavenumber $k$ illustrates boundary layers resolution, whereas  the second introduces an oscillatory 
Helmholtz component.
Uniform refinement, isotropic adaptive refinement, and anisotropic adaptive refinement are compared.
Let $\mathcal{J}=\{2j+1  \ : \ j=0,1,\ldots\}$ and $\lambda_m=(m^2+1)\pi^2$.
Since 
\beq\label{f1}
f(x,y)=\sum_{m\in \mathcal{J}} \f4{m\pi}\sin(m\pi x) \sin(\pi y),
\eeq
and $\|f\|_{\Omega}=1/\sqrt{2}$,
the partial sum $f_{\lambda_{\max}}$ up to $\lambda_m \le \lambda_{\max}$ satisfies
the relative truncation error
$$\tau^2=\f{\|f-f_{\lambda_{\max}}\|_{\Omega}^2}{\|f\|_{\Omega}^2} =   \f8{\pi^2}\sum_{\lambda_m> \lambda_{\max}, \ 
m \text{ odd }} \f{1}{m^2} \sim \f{4}{\pi} \lambda_{\max}^{-1/2},$$
so that the relative truncation error tolerance $\tau$ is determined by $\tau^2\sim 4\pi^{-1} \lambda_{\max}^{-1/2}$.
Therefore, the factor of the second term in the error estimate \eqref{rational_outer} satisfies
\beq\label{soltrunc}
\f{\lambda_{\max}^{-\alpha}\tau}{1-(\kappa_0^2/\lambda_{\max})^\alpha} \sim 
\f{2}{\sqrt{\pi}}\f{\lambda_{\max}^{-\alpha-1/4}}{1-(\kappa_0^2/\lambda_{\max})^\alpha}.
\eeq
The spectral interval is $I_1=[\lambda_{\min},\lambda_{\max}]$ with
$\lambda_{\min}=2\pi^2$, the first Dirichlet eigenvalue of $-\Delta$ on the unit square.
We choose $\lambda_{\max}=10^{10}$ and report the normalized truncation error bound corresponding to 
the second term in \eqref{rational_outer}
\beq\label{truncb}
\f{\lambda_{\max}^{-\alpha}\tau}{1-(\kappa_0^2/\lambda_{\max})^\alpha} \f{\|f\|_{\Omega}}{\|u\|_{\Omega}} 
\eeq
for several $\alpha$ in Table~\ref{reltab1}.  
Since the exact solution is not available,  we use the truncated  solution $u_{\rm{ref}}$ 
up to $\lambda_{2M-1}$ with $M=10^5$ (so that the series contains $10^5$ non-zero modes) 
as a reference in the error estimation.
\begin{table}[tbp]
\centering
\begin{tabular}{c|l|c|c|c|c}
\hline
\multicolumn{2}{c|}{$\alpha$}&0.01&0.1&0.3&0.7\\ 
\hline
\multirow{2}{*}{$f$ of \eqref{f1}}&$\kappa_0=0.25$ & 
7.57e-04 &2.42e-04 &7.79e-06&3.12e-09  \\
&$\kappa_0=18$& 2.01e-04& 8.04e-05& 5.94e-06 & 1.18e-08\\
\hline
\multirow{2}{*}{$f$ of \eqref{f2}}&$\kappa_0=0.25$ & 
1.97e-03 &6.84e-04 &2.74e-05&1.84e-08  \\
&$\kappa_0=18$& 1.86e-04& 7.64e-05& 6.05e-06 & 1.41e-08\\
\hline
\end{tabular}
\caption{Normalized truncation  error bound of \eqref{truncb} for $\lambda_{\max}=10^{10}$.}\label{reltab1}
\end{table}
\begin{figure}
\subfigure[$\kappa_0=0.25$]{\includegraphics[width=0.95\textwidth]{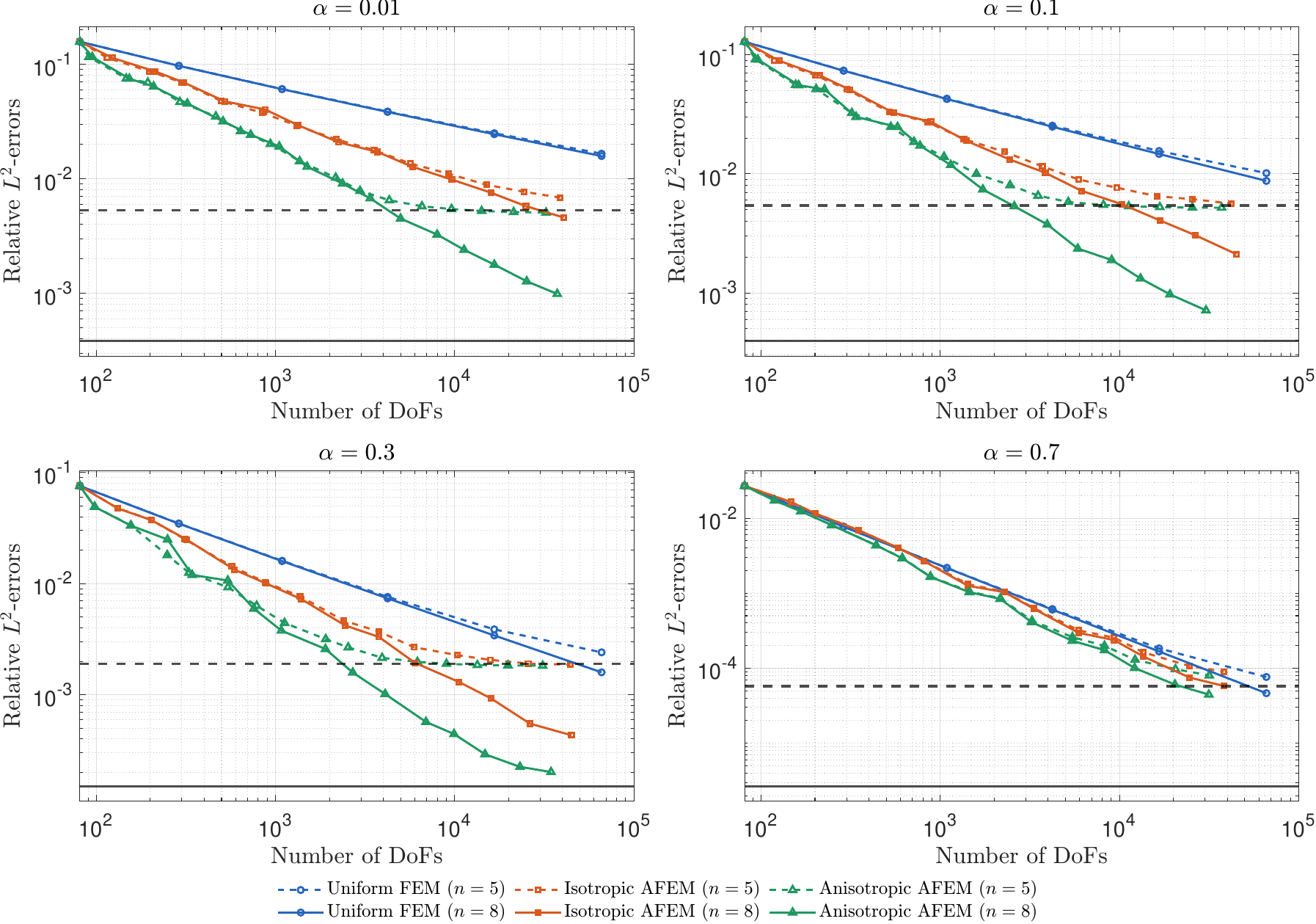}}
\subfigure[$\kappa_0=18$]{\includegraphics[width=0.95\textwidth]{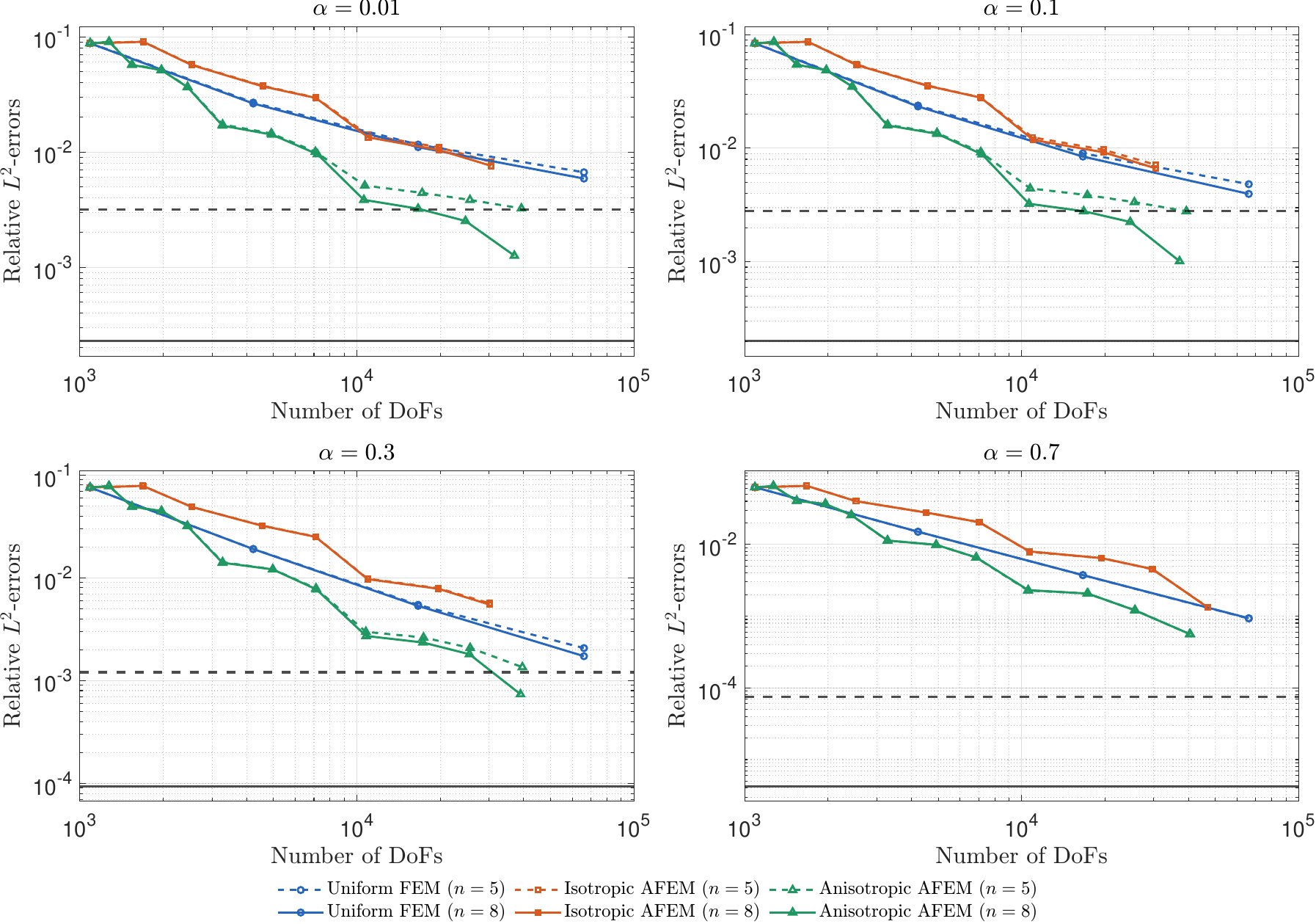}}
\caption{Relative $L^2$-errors of uniform, isotropic adaptive, and anisotropic adaptive finite element 
approximations  for $f(x,y)=\sin(\pi y)$ and  for $k_0=0.25$ and 18  with $k_0=k^{1/\alpha}$. 
Dashed and solid curves compare rational approximation orders $n=5,8$ for each $\alpha=0.01, 0.1, 0.3, 0.7$.
The black dashed and solid horizontal lines indicate the relative rational approximation error
estimated by $E_n\|f\|_{\Omega}/\|u\|_{\Omega}$ for $n=5$ and $n=8$, respectively,
where $E_n$ is defined as in Lemma~\ref{conv}.}\label{sine}
\end{figure}

The optimal rational approximants $\rr_n$ for $n=5, 8$ are computed via the Remez algorithm of 
Section~3.2 implemented  in barycentric form in $I_1$. The exponential convergence of the rational approximants
has been observed in Fig.~\ref{remezr}.

The computations use conforming $Q^1$ finite elements on rectangular meshes, implemented in \texttt{deal.II}
\cite{dealii}. 
All $n+1$ component problems share a mesh and are solved in parallel. 
The initial meshes consist of $8\times 8$ and $32\times 32$ cells
for $\kappa_0=0.25$ and $18$, respectively.
Adaptive marking uses  a bulk parameter $\theta=0.5$ in \eqref{dofler}, and directional refinement uses 
a threshhold ratio of $C_{\rm{an}}=3$.

The results are reported in Fig.~\ref{sine}.
The relative truncation error bounds in Table~\ref{reltab1} are  smaller than the errors observed in 
Fig.~\ref{sine}.
This indicates that $\lambda_{\max}$ is sufficiently large for the truncation contribution to be small
compared with  the rational approximation or finite element discretization errors.
For the smaller fractional order $\alpha$ such as $\alpha=0.01, 0.1$ and $0.3$, anisotropic adaptation  gives  
a significant advantage over uniform refinement and generally also over isotropic adaptation. 
This behavior is consistent with predominantly directional boundary layers. 
The influence of the rational approximation is illustrated by comparing the results for $n=5$ and $n=8$.
The black dashed/solid horizontal lines indicate the normalized rational approximation bound
$$E_n\f{\|f\|_{\Omega}}{\|u\|_{\Omega}},$$
which controls the relative rational approximation error corresponding to the first term in \eqref{rational_outer}.
For $\alpha=0.01$, $0.1$, and $0.3$, the anisotropic finite element errors tend to level off near these reference 
levels when $n=5$, whereas increasing the order to $n=8$ allows further error reduction. 
For the larger fractional order $\alpha=0.7$, the solutions are smoother, and adaptive refinement offers 
a less clear advantage. This is particularly evident for $\kappa_0=0.25$, where neither rapidly changing 
boundary layers nor  strong interior oscillations are present, so uniform refinement remains competitive. 
For $\kappa_0=18$, the dominant Helmholtz component introduces interior oscillations, and anisotropic adaptation
continues to provide an effective distribution of mesh resolution, achieving smaller errors with fewer degrees of
freedom than the other methods in the reported computations.

\begin{figure}
\subfigure[$\kappa_0=0.25$]{\includegraphics[width=0.95\textwidth]{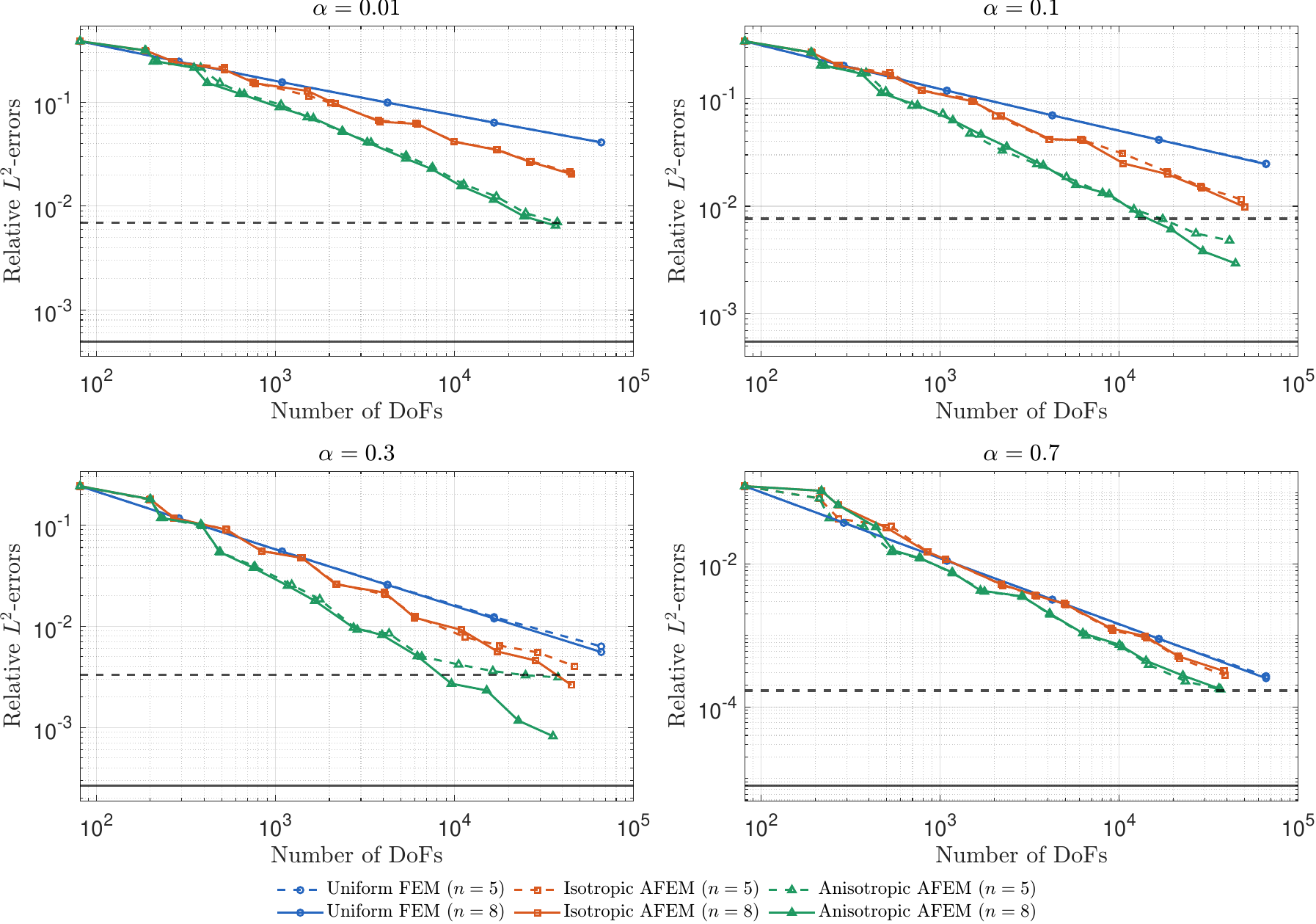}}
\subfigure[$\kappa_0=18$]{\includegraphics[width=0.95\textwidth]{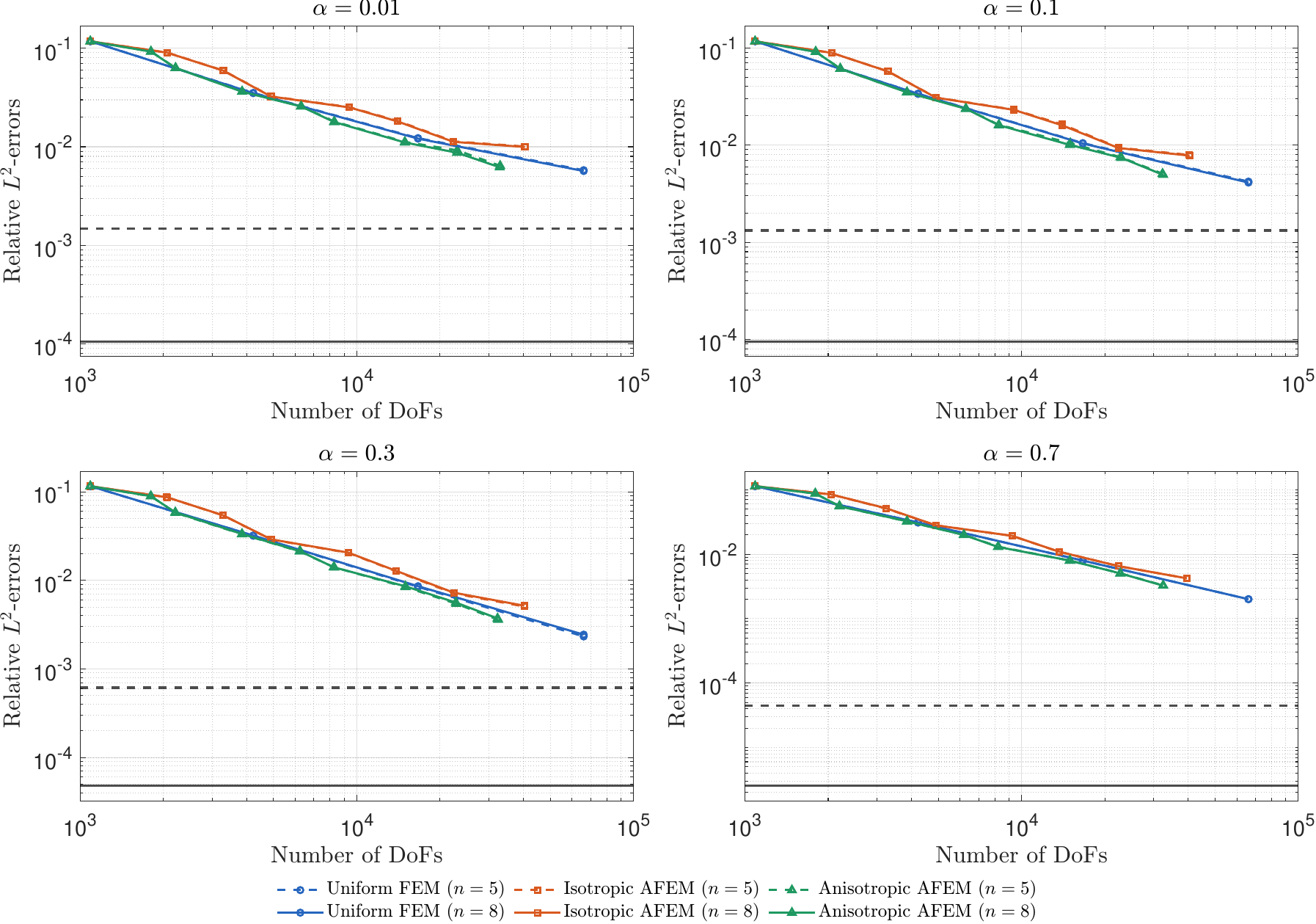}}
\caption{Relative $L^2$-errors of uniform, isotropic adaptive, and anisotropic adaptive finite element 
approximations  for the checkerboard source $f$ defined by \eqref{f2} and for $k_0=0.25$ and 18  with 
$k_0=k^{1/\alpha}$. 
Dashed and solid curves compare rational approximation orders $n=5,8$ for each $\alpha=0.01, 0.1, 0.3, 0.7$.
The black dashed and solid horizontal lines indicate the relative rational approximation error
estimated by $E_n\|f\|_{\Omega}/\|u\|_{\Omega}$ for $n=5$ and $n=8$, respectively, 
where $E_n$ is defined as in Lemma~\ref{conv}.}\label{checkerboard}
\end{figure}

For the second test, we consider the checkerboard source
\beq\label{f2}
f(x,y)=
\left\{
\begin{array}{ll}
 1, & (x-\tfrac12)(y-\tfrac12)>0,\\
-1, & \text{otherwise}.
\end{array} \right.
\eeq
This source introduces  interior layers along $x=1/2$ and
$y=1/2$, in addition to the boundary layers associated with the homogeneous
Dirichlet condition. It therefore tests directional refinement in both
coordinate directions and near the intersection of the layers.
As in the the first example, we use $\alpha\in\{0.01,0.1,0.3,0.7\}$, $\kappa_0\in\{0.25,18\}$, and $n\in\{5,8\}$, 
with the rational approximation interval $[2\pi^2,10^{10}]$.
For error evaluation, we take the reference solution $u_{\rm{ref}}$ containing all nonzero modes
satisfying $\lambda_{m\ell}:=\pi^2(m^2+\ell^2)\le 2.01\times10^{10}$ (so that it contains $10^9$ nonzero modes).

Let $\mathcal J=\{4j+2:j=0,1,\ldots\}$. The Fourier series of the source is
\beq\label{f2series}
f(x,y)=\frac{64}{\pi^2} \sum_{m,\ell\in\mathcal J} \frac{\sin(m\pi x)\sin(\ell\pi y)}{m\ell}.
\eeq
Since $\|f\|_{\Omega}=1$, the relative source truncation error up to $\lambda_{\max}$ satisfies
\beq\label{checkerboard_source_tail}
\tau^2=\frac{\|f-f_{\lambda_{\max}}\|_{\Omega}^2}{\|f\|_{\Omega}^2}
=\frac{1024}{\pi^4} \sum_{\substack{m,\ell\in\mathcal J\\\lambda_{m\ell}>\lambda_{\max}}}
\frac{1}{m^2\ell^2} \sim\frac{16}{\pi}\lambda_{\max}^{-1/2},
\eeq
which leads us to $\tau\sim4\pi^{-1/2}\lambda_{\max}^{-1/4}$.
The corresponding solution truncation bounds  from \eqref{truncb} are reported in Table~\ref{reltab1}.
These bounds lie below the measured errors on the tested meshes, 
although the separation is modest for $\alpha=0.01$ and $\kappa_0=0.25$.

The convergence results are presented in  Fig.~\ref{checkerboard}.
Anisotropic refinement is particularly effective for small $\alpha$ and $\kappa_0=0.25$,
where the solution exhibits boundary and interior layers with strong directional variation.
Increasing the rational approximation order from $n=5$ to $n=8$ is particularly beneficial for the anisotropic 
computations with $\kappa_0=0.25$ and $\alpha=0.1$ and $0.3$.
For $\alpha=0.01$, the $n=8$ errors remain well above the corresponding rational approximation bound on the meshes 
considered. For $\kappa_0=18$, the two orders produce similar errors, consistent with finite element discretization 
remaining the dominant contribution.

Table~\ref{refinement_history} summarizes the  cumulative percentages
of $x$-only, $y$-only, and $xy$ refinement flags over all applied  refinement steps   of anisotropic AFEM with $n=8$,
where $xy$ denotes refinement in both coordinate directions.
The percentages are computed from the total numbers of flagged parent cells.
For $\kappa_0=0.25$, refinement in a single coordinate direction is more frequent for smaller $\alpha$, 
consistent with the sharper boundary and interior layers. 
The nearly equal percentages of $x$-only and $y$-only refinement reflect the symmetry of the problem.
Small values of $\alpha$ also produce strongly elongated elements, that is,  
the largest element aspect ratio for the mesh of the last refinement cycle, 
$r_{\max}:=\max_{T\in\tT_h}\{h_{x,T}/h_{y,T}, h_{y,T}/h_{x,T}\}=2^{10}$ and $2^{11}$ 
for $\alpha=0.01$ and $0.1$, respectively,  compared with $r_{\max}=2^4$ for $\alpha=0.7$.
For $\kappa_0=18$, approximately $76\sim78\%$ of the total refinement flags request refinement in both directions. 
This is consistent with the need to resolve interior oscillations in both coordinate directions.

\begin{figure}[tbp]
\subfigure[Final mesh for $\kappa_0=0.25$, $\alpha=0.01$, and $n=8$ after 15 cycles
starting from $8\times 8$ cells]
{\includegraphics[width=0.48\textwidth]{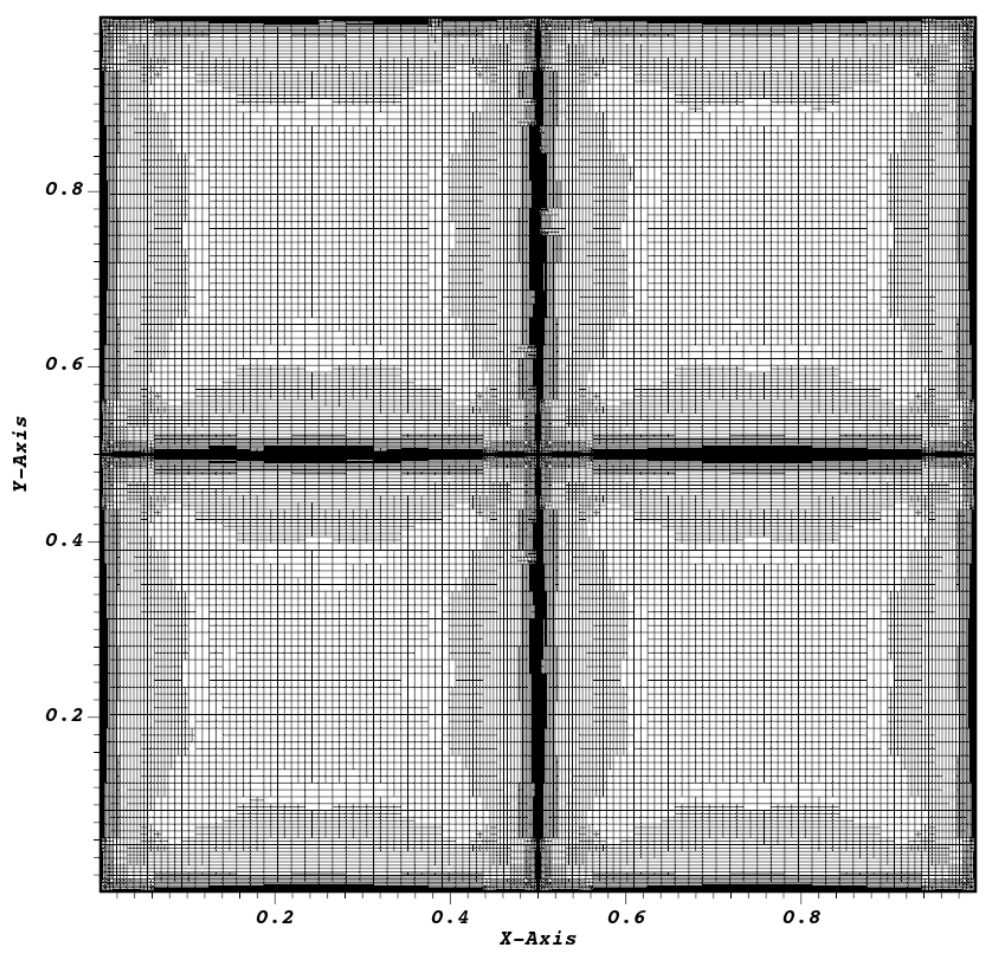}}
\subfigure[Final mesh for $\kappa_0=18$, $\alpha=0.01$, and $n=8$ after 8 cycles
starting from $32\times32$ cells]
{\includegraphics[width=0.48\textwidth]{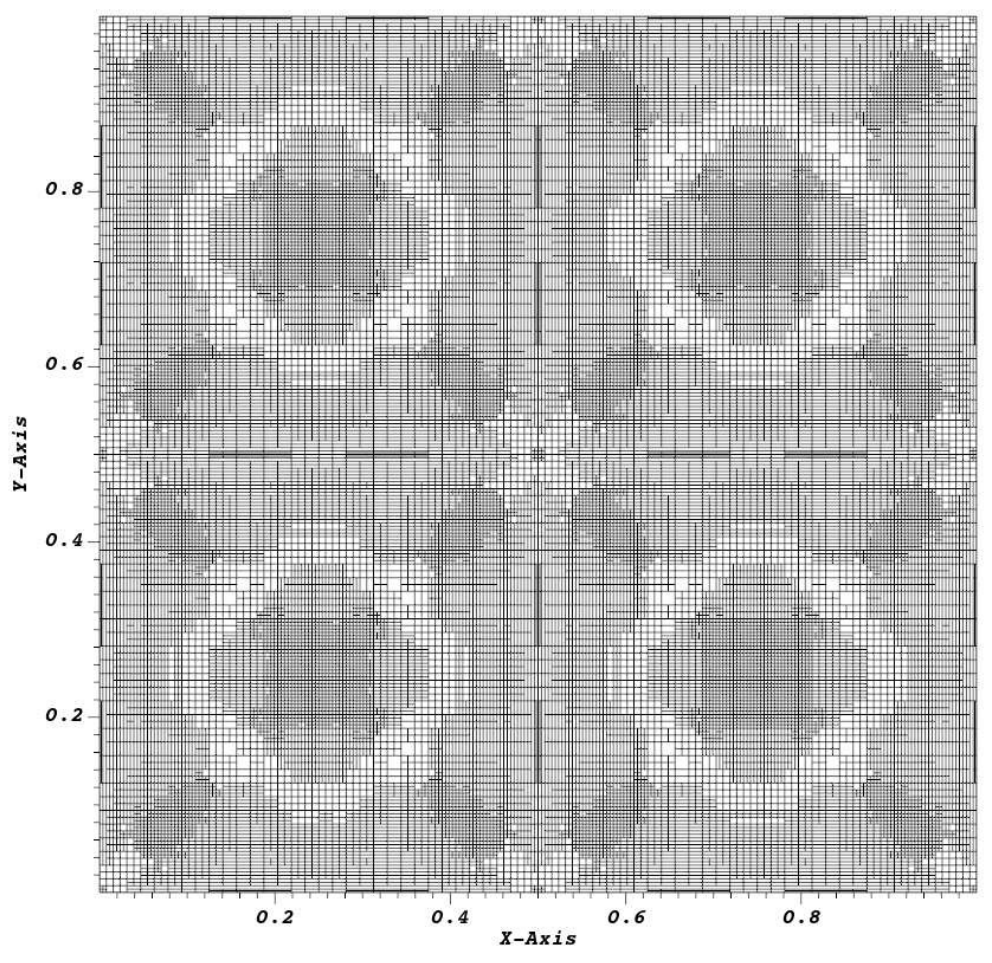}}
\subfigure[Solution for $\kappa_0=0.25$, $\alpha=0.01$, and $n=8$ on the final mesh]
{\includegraphics[width=0.48\textwidth]{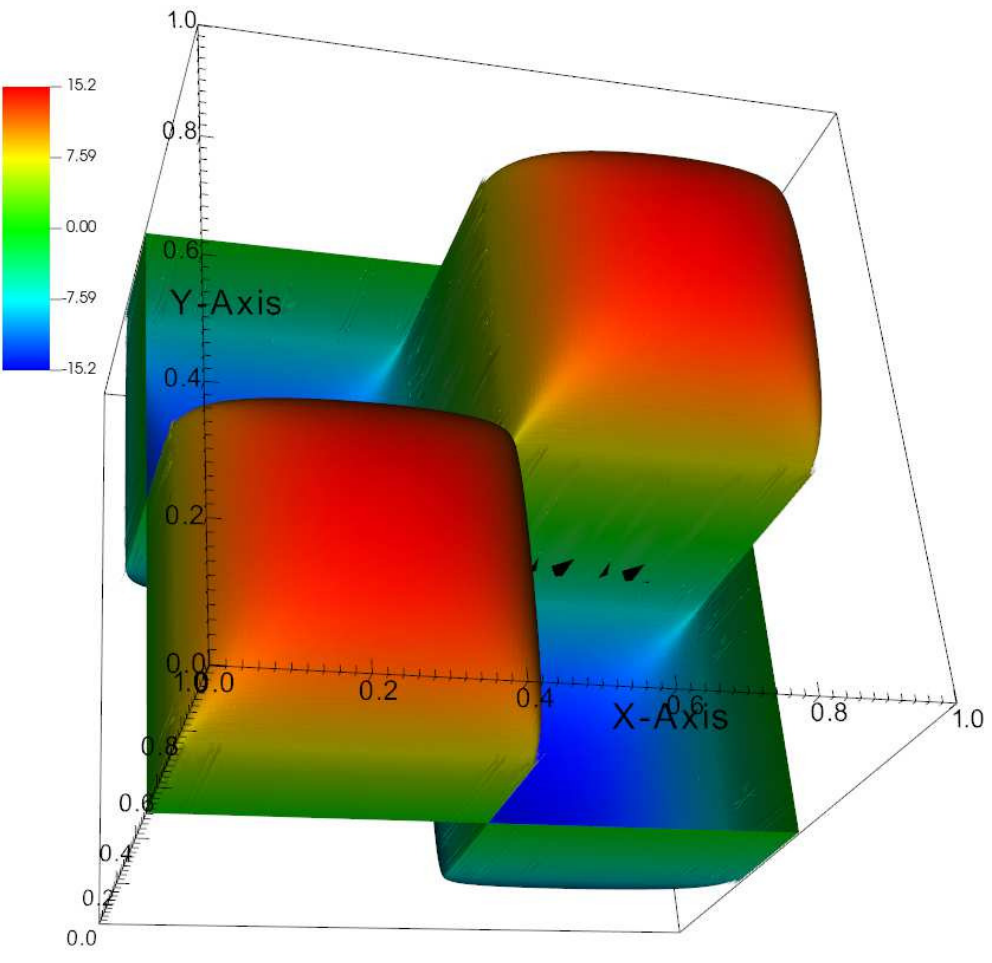}}
\subfigure[Solution for $\kappa_0=18$, $\alpha=0.01$, and $n=8$ on the final mesh]
{\includegraphics[width=0.48\textwidth]{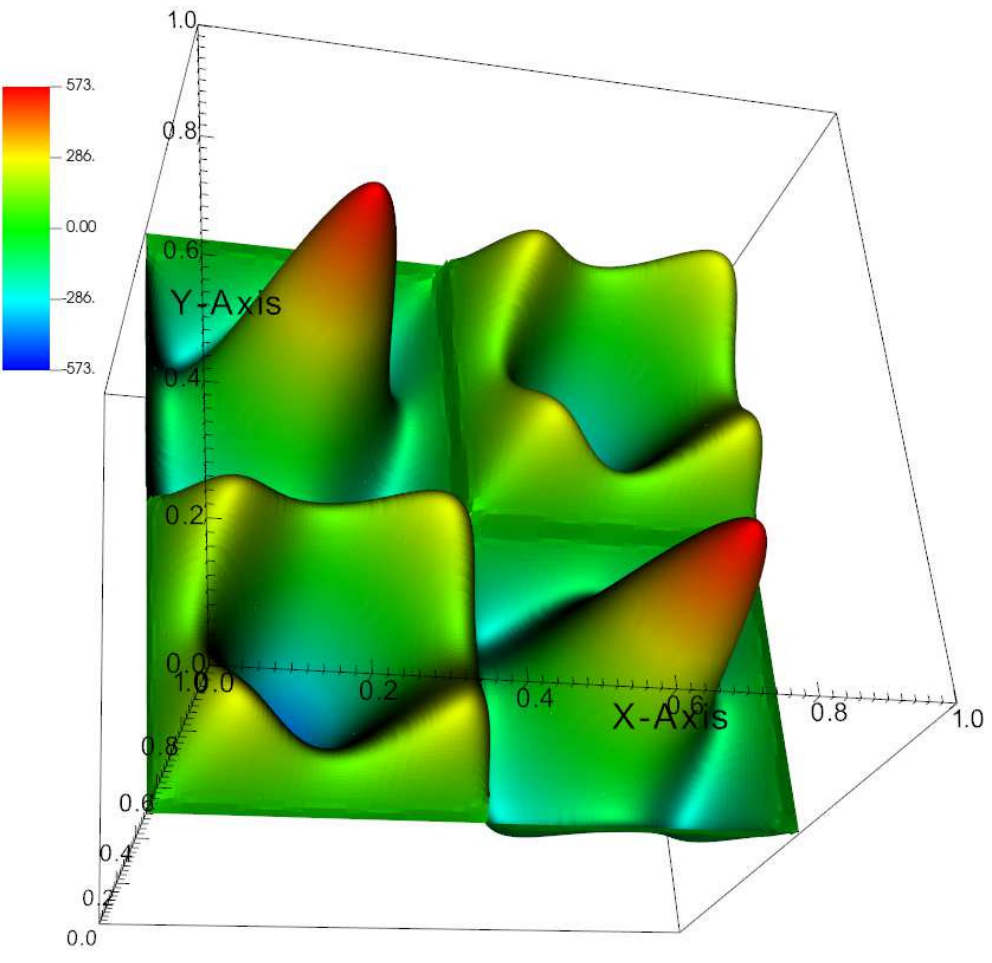}}
\caption{Final anisotropic meshes (top) and finite element solutions (bottom) for the checkerboard problem 
with $\alpha=0.01$ and $n=8$. The left and right columns correspond to $\kappa_0=0.25$ and $18$,
respectively. }\label{checkerboard_sol_mesh}
\end{figure}

Fig.~\ref{checkerboard_sol_mesh} shows the solutions and final anisotropic meshes for $\alpha=0.01$, $n=8$, and 
$\kappa_0=0.25$ and $18$. For $\kappa_0=0.25$, elongated elements concentrate near the boundary and interior layers, 
with refinement directed predominantly normal to each layer. 
For $\kappa_0=18$, refinement extends more broadly through the interior to resolve the oscillatory solution structure.
These mesh patterns complement the refinement statistics in Table~\ref{refinement_history} and the error comparisons 
in Fig.~\ref{checkerboard}.

\begin{table}[tbp]
\centering
\small
\setlength{\tabcolsep}{5pt}
\begin{tabular}{ccrrrrrr}
\hline
$\kappa_0$ & $\alpha$ & $n$ & Cycles & $x$ only (\%) & $y$ only (\%) & $xy$ (\%) & $r_{\max}$ \\
\hline
0.25 & 0.01 & 8 & 15 & 23.83 & 23.66 & 52.51 & $2^{10}=1024$ \\
0.25 & 0.1 & 8 & 15 & 20.57 & 21.25 & 58.18 & $2^{11}=2048$ \\
0.25 & 0.3 & 8 & 14 & 15.10 & 16.16 & 68.74 & $2^{8}=256$ \\
0.25 & 0.7 & 8 & 14 & 13.71 & 13.66 & 72.62 & $2^{4}=16$ \\
\hline
18 & 0.01 & 8 & 8 & 11.30 & 11.27 & 77.43 & $2^{4}=16$ \\
18 & 0.1 & 8 & 8 & 11.95 & 11.96 & 76.10 & $2^{4}=16$ \\
18 & 0.3 & 8 & 8 & 11.80 & 11.81 & 76.39 & $2^{3}=8$ \\
18 & 0.7 & 8 & 8 & 11.23 & 11.29 & 77.48 & $2^{3}=8$ \\
\hline
\end{tabular}
\caption{Cumulative percentages of $x$-only, $y$-only, and $xy$ refinement flags for anisotropic AFEM in the 
checkerboard problem with $n=8$. 
Percentages are computed from the total numbers of flagged parent cells over all applied refinement steps.
Here $r_{\max}=\max_{T\in\mathcal T_h}\max\{h_{x,T}/h_{y,T},h_{y,T}/h_{x,T}\}$ is the largest element aspect 
ratio for the mesh of the last refinement cycle.}
\label{refinement_history}
\end{table}

\begin{figure}[tbp]
\begin{center}
\includegraphics[width=\textwidth]{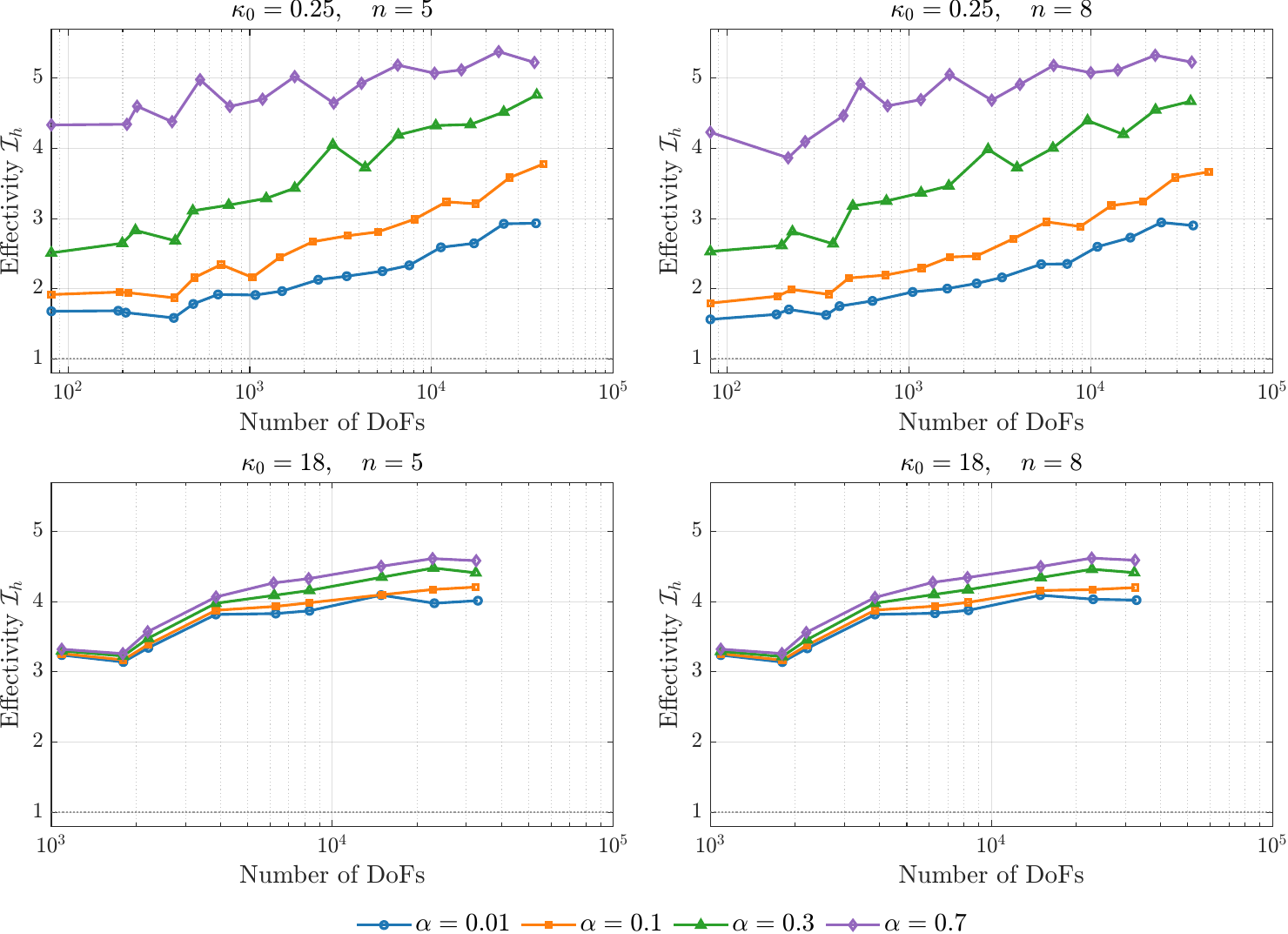}
\caption{Effectivity indices of the weighted residual estimator vs.  the number of DoFs during anisotropic adaptive 
refinement.}\label{effectivity}
\end{center}
\end{figure}

Fig.~\ref{effectivity} presents the effectivity indices of the weighted residual-based error estimator 
$\mathcal{I}_h$ defined by
$$\mathcal{I}_h^2:=\f{\eta^2+\osc^2}{\|E\|_{\hH}^2}= 
\f{\sum_{j=0}^n \nu_j^{-1}(\eta_j^2+\osc_j^2)}{\sum_{j=0}^n 
\nu_j^{-1}\|u_j-u_{j,h}\|_{\kappa_j,\Omega}^2}.$$
These indices quantify the sharpness of the estimator relative to the actual weighted component energy error.
Here we use spectrally truncated solutions for reference solutions to component problems.
Throughout refinement histories, the effectivity indices remain between $1.56$ and $5.38$, 
indicating that the estimator consistently overestimates the weighted energy error by a moderate factor. 
The histories for $n=5$ and $n=8$ exhibit similar overall behavior, with no deterioration
in estimator sharpness  as the rational approximation order increases.
The indices are generally closer to unity for smaller $\alpha$, particularly, when $\kappa_0=0.25$,
indicating sharper estimates in the layer-dominated cases.
The observed effectivity indices are comparable in magnitude to those reported for conventional residual estimators
in \cite{hybrid_estimator}, although their hybrid estimator yields indices closer to unity on their benchmarks.

\bibliographystyle{abbrv}
\bibliography{biblio}

\end{document}